\documentclass[11pt]{article}
\usepackage[T1]{fontenc}
\usepackage[utf8]{inputenc}
\usepackage{lmodern,amsmath,amssymb,amsthm,mathrsfs,bm}
\usepackage[a4paper,margin=28mm]{geometry}
\usepackage{enumitem}
\usepackage[hidelinks]{hyperref}
\newtheorem{theorem}{Theorem}[section]
\newtheorem{proposition}[theorem]{Proposition}
\newtheorem{lemma}[theorem]{Lemma}
\newtheorem{corollary}[theorem]{Corollary}
\theoremstyle{definition}

\newtheorem{example}[theorem]{Example}
\theoremstyle{remark}

\newtheorem*{remark*}{Remark}
\numberwithin{equation}{section}
\newcommand{\dd}{\mathrm d}
\newcommand{\one}{\mathbf1}
\newcommand{\E}{\mathbb E}
\newcommand{\Pp}{\mathbb P}
\newcommand{\N}{\mathbb N}
\newcommand{\R}{\mathbb R}
\newcommand{\norm}[1]{\lVert#1\rVert}
\setlist[enumerate,1]{label=(\roman*),leftmargin=2.2em,itemsep=4pt}
\allowdisplaybreaks[2]
\title{Right realizations of non-local superprocesses with~possible~explosion}
\hypersetup{pdfauthor={Wenjing Zhang and Xiaowen Zhou}}
\newcommand{\authoremail}[1]{\newline\hspace*{1.8em}\href{mailto:#1}{\texttt{#1}}}
\author{Wenjing Zhang\thanks{School of Mathematical Sciences, Beijing Normal University, Beijing, China.%
  \authoremail{zhangwenjing@mail.bnu.edu.cn}}
  \and
  Xiaowen Zhou\thanks{Department of Mathematics and Statistics, Concordia University, Montreal, Canada.%
  \authoremail{xiaowen.zhou@concordia.ca}}}
\date{December 30, 2026}
\begin{document}
\maketitle
\vspace{-1.5\baselineskip}
\begin{abstract}
We consider superprocesses with non-local branching and a conservative Borel
right spatial motion. For offspring measures of mass at most one we retain
the usual integrability conditions. For larger offspring measures we require
only a uniform bound on the birth rate per unit of population mass, allowing
infinite first moments and explosion in finite time. We prove that the process
absorbed at explosion admits a Borel right realization, which is Hunt if the
spatial motion is Hunt. The construction couples the full process with all
its truncations obtained by suppressing births of mass greater than $n$,
$n=1,2,\ldots$. Almost surely, on each compact time interval before explosion,
the truncated paths agree with the full path for all sufficiently large $n$.
The truncated cumulants increase to the least solution of the cumulant
equation. The cumulant of the transition law restricted to finite measures
is the greatest solution. We characterize uniqueness for each bounded
nonnegative Borel initial function. Uniqueness for all such functions is equivalent to
conservativeness on finite measures.
In the special case of trivial spatial motion, the lifetime distribution has
a continuous density on $(0,\infty)$ even when the branching mechanism
depends on position.
\end{abstract}


\section{Introduction}\label{sec:introduction}
We consider superprocesses with non-local branching and allow the total mass to explode
in finite time. A birth at $x$ may place mass outside $\{x\}$.
Silverstein~\cite[Sections~2--4]{Silverstein} allowed such births in his study of
branching semigroups on finite measures and, in a special case, described successive
generations arising from Poisson births. Li~\cite{Li1992Random} obtained a non-local
superprocess as a limit of particle systems in which the dispersal distribution of
each parent's offspring is chosen at random. He also treated multitype branching on
a product space~\cite{Li1992Multitype}. Dawson, Gorostiza and
Li~\cite[Section~3]{DGL} proved convergence of finite-dimensional distributions for
rescaled particle systems with non-local branching.

Once the transition probabilities have been specified, there remains
the question of realizing the superprocess as a right process. Can this
be done for every conservative Borel right motion without a first-moment
bound on large offspring measures? We construct such a realization
for the superprocess absorbed at explosion.

For a compact metrizable spatial state space,
Watanabe~\cite[pp.~150--155]{Watanabe} obtained Hunt realizations by
proving the Feller property of the superprocess semigroup. His examples
already include the local branching mechanism $q\mapsto -q^\alpha$,
$0<\alpha<1$, for which large births have infinite mean mass and
explosion is possible. For local branching, Fitzsimmons~\cite{Fitz1988}
used a Ray topology to treat an arbitrary conservative Borel right
motion on a Lusin metrizable space. The resulting superprocess is
Borel right in the weak topology induced by the original topology of
the spatial state space~\cite[pp.~39--40]{Fitz1992}. His assumptions
included a uniform second-moment bound on large births.

For critical superprocesses, Dynkin~\cite[Theorem~2.1 and
Section~6.3]{Dynkin1993} obtained a right version in a time-inhomogeneous
setting. In the local case he required only a first-moment bound on
large births. Kuznetsov~\cite[pp.~221--222]{Kuz1994} extended the
regularity result to supercritical superprocesses with finite first
moments of the total mass. As he pointed out, the existence theorem
of Dynkin~\cite{Dynkin1994} already covered non-local branching
mechanisms for which these moments may be infinite. That construction
assumes a c\`adl\`ag spatial motion and an additional condition on the
tail of the branching kernel~\cite[Section~2.7]{LiBook}.

For non-local branching with a Hunt motion and an admissible
branching clock, Leduc~\cite[Theorem~1.2]{Leduc} obtained a Hunt version
under a second-moment bound and a condition relating the branching
kernel to the jumps of the motion. When branching takes place in
ordinary time, Li~\cite[Theorem~5.11]{LiBook} showed that the Borel
right and Hunt properties pass from the conservative spatial motion
to the superprocess without this compatibility condition. He retained
a uniform first-moment bound on large offspring measures.

For births of mass greater than one we require only a uniform
bound on the birth rate per unit of population mass. We retain Li's
assumption on the spatial motion and his integrability conditions for
offspring measures of mass at most one~\cite[(2.28)]{LiBook}. The offspring
kernel may have an infinite first moment at every site, and the rate
of births of mass greater than $n$ need not tend to zero uniformly in
space as $n\to\infty$ (Example~\ref{ex:infinite-mean-no-tail}).

The space of finite measures carries its weak topology. As in
Watanabe~\cite[Section~1]{Watanabe}, we adjoin an absorbing state to
which finite measures converge precisely when their total masses tend
to infinity. In this topology we establish a Borel right
realization of the superprocess absorbed at explosion and show that
it is Hunt whenever the spatial motion is Hunt
(Theorem~\ref{thm:realization}).

Following~\cite[Appendix~A.3]{LiBook}, we call a process Borel right if it
has Borel transition kernels and right-continuous paths and is strong Markov with
respect to the usual augmentation of its natural filtration under every initial law.
Left limits in the given state space are not required. Kuznetsov~\cite[pp.~221--222]{Kuz1994},
following Dynkin~\cite{Dynkin1994}, requires such limits in his definition of a right
Markov process. A Hunt process is a quasi-left-continuous right process. Thus, for
stopping times $T_n\uparrow T$, its states at $T_n$ converge almost surely to its
state at $T$ on $\{T<\infty\}$. For a finite initial measure,
the first passage times of the total mass above $n=1,2,\ldots$ increase
to the explosion time, which we call the lifetime. If the lifetime is
finite, each passage time precedes it. Thus the lifetime is predictable,
and quasi-left-continuity requires convergence to the absorbing state
at explosion.

To pass from the weak topology induced by a Ray topology for
the motion to the original weak topology, Li~\cite[Proposition~5.9]{LiBook}
used the finiteness of the discounted mean measures at bounded stopping
times. Even for a conservative superprocess the expected total mass
can be infinite at every positive time, as in the example of
Fleischmann and Sturm~\cite[Section~1.3 and Theorem~2]{FleischmannSturm} with Neveu's
local branching mechanism.
For each integer $n\ge1$, suppressing births of mass
greater than $n$ restores the first-moment bound, so the realization theorem
in~\cite[Theorem~5.11]{LiBook} applies to each truncation.
We couple all the truncations on a single family tree
(Section~\ref{sec:construction}).

Each family evolves with births of mass greater than one
suppressed. Given the family path, we generate these births by a Poisson
random measure. Each birth starts a new family from the entire offspring
measure, while the parent family continues to evolve. At cutoff $n$ we
omit births of mass greater than $n$ and their descendants. The truncated
population measures thus increase with $n$.

In the construction of Abraham and Delmas~\cite[Section~3]{AbrahamDelmas},
each generation determines the immigration rate of the next. A related
construction uses state-dependent immigration to change the branching
mechanism of a superprocess~\cite[Section~12.4, Example~12.1]{LiBook}.
For locally branching stable superprocesses, Mytnik and Villa~\cite[Lemma~1]{MV}
coupled a truncation to the full process up to the first omitted jump.
X.~He~\cite[Section~2]{He} continued the additional population separately to preserve
the order of the two measures. For a continuous-state branching process in a varying
environment, Fang and Li~\cite{FangLi} replaced each large jump size $z$ by
$z\wedge n$ in the stochastic equation. Li and Li~\cite{LiLi2024} applied this
truncation coordinatewise in the finite-type case and used the agreement of successive
truncations before the total mass first reached or exceeded $n$.

In our construction the lifetime is the first accumulation time of births
of mass greater than one. Only finitely many such births occur on each compact
interval before explosion, so all sufficiently large truncations agree with
the full process there. At every finite time at or after
explosion, the total masses of the truncations tend to infinity as
the cutoff increases.

We define the type of a family to be the least integer cutoff
at which it is retained. The root has type one. The population measures
of the different types form a Borel right process in the product topology.
The first $n$ coordinates sum to the truncation at $n$.
Summing all coordinates and identifying infinite total mass with the absorbing
state gives the full process. We show that two initial vectors with the same
image under this projection give the same projected law at each fixed time.
This allows us to verify the right process criterion in~\cite[Theorem~A.16]{LiBook}.

When the motion is Hunt, the first $n$ coordinates are jointly quasi-left-continuous
even at stopping times of the full vector. Although summation is discontinuous
in the product topology, the partial sums converge almost surely to the absorbed
process uniformly on compact time intervals in the topology at explosion.
This gives quasi-left-continuity of the absorbed process.

It remains to determine which solution of the cumulant equation gives the Laplace
functional of the transition law restricted to finite measures.
At the zero function the Laplace functional of each truncation
is one. For the restricted law at time $t$, the value at zero is the
probability that the lifetime exceeds $t$.

We first consider bounded Borel functions with a strictly positive lower bound, as
in El Karoui and Roelly~\cite[Sections~1.2--1.3]{EKR}. For such initial
functions the solution is unique. For a bounded nonnegative Borel function
$f$, the truncated cumulants increase to the least solution from $f$,
while the solutions from $f+\varepsilon1$ decrease to the greatest
solution as $\varepsilon\downarrow0$. Both families of extremal
solutions form semigroups. The greatest solution gives the Laplace functional
before explosion (Theorem~\ref{thm:cumulants}).

On a finite space with no spatial motion, the site masses
form a multitype continuous-state branching process and the cumulant
equation reduces to a finite system of backward equations.
For a class of pure-jump processes,
Ji\v{r}ina~\cite[Theorems~3.4--3.5]{Jirina} showed that
uniqueness with zero terminal value implies conservativeness. He also proved the
converse for one type. In the general one-type case,
Silverstein~\cite[Theorem~4]{Silverstein1968} gave the L\'evy--Khintchine
representation of the branching mechanism and proved that the backward equation
determines a unique cumulant semigroup for strictly positive Laplace parameters.
Watanabe~\cite[Theorem~1]{Watanabe1969} characterized two-type processes by their
semigroups of Laplace exponents. For any finite number of types, Ryzhov and
Skorokhod~\cite[p.~706]{RyzhovSkorokhod} conjectured that uniqueness at zero is
equivalent to uniqueness for every initial parameter in the product of closed
complex left half-planes. Li and Li~\cite{LiLi2024} proved the conjecture and
showed that both conditions are equivalent to conservativeness.

In the multitype case, Chaumont and
Lamoureux~\cite[Theorems~3.1--3.3]{ChaumontLamoureux2026} gave
sufficient integral conditions on the branching mechanism for
conservativeness and for explosion with positive probability.
In the two-type cyclic case, where each type grows only through
reproduction by the other, they obtained a necessary and sufficient
integral criterion for conservativeness.

For regular affine processes on $\R_+^m\times\R^n$ with no killing, consider
the Riccati system for the first $m$ coordinates with the last $n$ coordinates
set to zero. Duffie, Filipovi\'c and Schachermayer~\cite[Proposition~9.1]{DFS}
proved that uniqueness of the zero solution in $\R_-^m$ implies
conservativeness. Mayerhofer, Muhle-Karbe and Smirnov~\cite{MMS} proved the
converse. For $u\in\R_-^m$, they also showed that the first $m$ components
of the transform exponent at $(u,0)$ give the least solution in $\R_-^m$
starting from $u$. Changing signs gives the greatest nonnegative solution
in our convention for Laplace exponents.

For one-type branching processes in varying environments, Fang and Li~\cite{FangLi}
proved uniqueness for every strictly positive terminal value under their
admissibility conditions. At zero, the greatest solution determines the
probability of no explosion by the terminal time.

For the superprocesses considered here, conservativeness on finite measures,
uniqueness at zero and uniqueness for every bounded nonnegative Borel initial
function are equivalent. Even when explosion is possible,
we can characterize uniqueness for each initial function $f$.
Suppose the process starts from a unit mass at $x$. The two extremal
solutions differ at $(t,x)$ if and only if there is positive probability
that the process explodes by time $t$ and the integrals of $f$ against
the truncated populations at time $t$ remain bounded as the cutoff
increases. On a finite space strict positivity of $f$
implies a positive lower bound and hence uniqueness. On $\N$ we
construct a strictly positive $f$ for which the two solutions differ
at every site and every positive time (Proposition~\ref{prop:separation}).

We use the same estimate on the truncated paths to establish
the right process property and to identify the cumulant of the
restricted transition law. Since each truncation
retains only finitely many large births on bounded time intervals,
births of arbitrarily large mass must precede a finite explosion.
The total mass is then unbounded, but families may lose mass after birth.
A comparison with a quadratic branching mechanism and a supermartingale
inequality give a bound, uniform in the cutoff, on the probability of
returning from high mass to a fixed lower level within a given time.

Fix $t>0$. This bound and the ordering of the truncations give
the following estimate. Almost surely on the event of explosion by
time $t$, for each $K>0$ there is a time $s$ before explosion such
that all sufficiently large truncations have mass at least $K$
throughout $[s,t]$. Together with eventual agreement on $[0,s]$,
this gives uniform convergence to the absorbed path on $[0,t]$.
For sufficiently large cutoffs, replacing $f$ by $f+\varepsilon1$
in the Laplace functional at time $t$ introduces a factor of at most
$e^{-\varepsilon K}$ in the integrand on this event. Since $K$ is
arbitrary, taking the cutoff to infinity before letting
$\varepsilon\downarrow0$ removes the contribution of paths on which
explosion occurs by time $t$.

In Section~\ref{sec:cumulants} we extend the formula in~\cite[Theorem~5.16]{LiBook}
for the joint Laplace transform of the terminal measure and a weighted occupation
integral. We restrict the joint law to the event that the lifetime exceeds the
terminal time. We also compare the full process and its truncations,
each killed at a fixed mass level. On bounded time intervals we compute
the probability that the killed paths differ and prove convergence of
their laws in total variation.

Section~\ref{sec:lifetime} concerns the distribution of the lifetime. When the
branching mechanism maps constants to constants, the total mass is a
continuous-state branching process and the classical explosion criterion
applies~\cite{CPU13}. More generally, we bound the lifetime
distribution by comparing the values of the mechanism on constants with
two scalar branching mechanisms (Proposition~\ref{prop:lifetime-comparison}).
A single model with spatially varying stable branching attains
both bounds to first order along different sequences of times decreasing
to zero (Example~\ref{ex:stable-sharpness}).

Li~\cite[(5.11) and Theorem~5.4]{Li2014} studied an increasing,
time-inhomogeneous superprocess with non-local branching and trivial
spatial motion. For a family of shifted branching mechanisms, he
determined the law of the explosion time of the total mass and, given
that time, the conditional law of the process before explosion.
In our time-homogeneous setting, we show that without spatial motion
the lifetime has a continuous density on $(0,\infty)$ even when the
branching mechanism varies with position. Continuous deterministic
motion can produce an atom at a positive time.

\section{Branching mechanisms and main results}\label{sec:setup}
Let $E$ be a nonempty Lusin metrizable space. Write $M(E)$ for the finite nonnegative Borel measures on $E$, equipped with the weak topology, and set $M(E)^\circ:=M(E)\setminus\{0\}$. Let $B(E)$ denote the bounded real Borel functions, with supremum norm $\norm{\cdot}$. A superscript $+$ denotes the nonnegative functions, and
\[
 B(E)^{++}:=\{f\in B(E):\inf_{x\in E}f(x)>0\}.
\]
For a measure $\mu$ and an integrable function $f$, write $\mu(f):=\int_E f\,\dd\mu$. For nonnegative extended functions we use the extended integral, with $e^{-\infty}:=0$ and integral zero against the zero measure. We use $1$ for the constant function equal to one, so $\mu(1)=\mu(E)$. Write $\mathcal B(S)$ for the Borel $\sigma$-field of a topological space $S$. Let $(P_t)_{t\ge0}$ be the transition semigroup of a conservative Borel right process on $E$. In particular, $P_t1=1$. Branching takes place with respect to ordinary time.

Let $b\in B(E)$, $c\in B(E)^+$, and let $\eta(x,\dd y)$ be a positive kernel with $\sup_x\eta(x,E)<\infty$. Set $\eta(x,f):=\int_E f(y)\eta(x,\dd y)$. Let $H(x,\dd\nu)$ be a Borel kernel from $E$ to $M(E)^\circ$. For $x\in E$ and $\nu\in M(E)$, let $\nu_x$ denote the restriction of $\nu$ to $E\setminus\{x\}$. Throughout the paper we assume
\begin{align}
 A&:=\sup_{x\in E}\int_{\{\nu(1)\le1\}}
       \bigl[\nu(\{x\})^2+\nu_x(1)\bigr]H(x,\dd\nu)<\infty,
       \label{eq:small-bound}\\
 L&:=\sup_{x\in E}H(x,\{\nu:\nu(1)>1\})<\infty.
       \label{eq:large-bound}
\end{align}
The branching mechanism is
\begin{equation}\label{eq:mechanism}
\begin{split}
 \phi(x,f):={}&b(x)f(x)+c(x)f(x)^2-\eta(x,f)\\
 &+\int_{M(E)^\circ}
 \bigl[e^{-\nu(f)}-1+\one_{\{\nu(1)\le1\}}\nu(\{x\})f(x)\bigr]
 H(x,\dd\nu),\qquad f\in B(E)^+.
\end{split}
\end{equation}
In~\eqref{eq:mechanism}, $b(x)f(x)$ is the local drift term and $c(x)f(x)^2$
describes quadratic branching at $x$. The linear kernel $\eta$ may
redistribute mass. The kernel $H(x,\dd\nu)$ allows for both local and
non-local births. A birth at $x$ is purely local if $\nu=r\delta_x$ for
some $r>0$. If $\nu_x(1)>0$, some offspring mass is placed away from $x$,
and some may also be placed at $x$.

We compensate only the mass at the parent's location and only for $\nu(1)\le1$.
For these measures, \eqref{eq:small-bound} imposes a second-moment bound on
the mass at the parent's location and a first-moment bound on the mass placed
elsewhere. This is equivalent to the corresponding part of the moment condition
in~\cite[(2.28)]{LiBook}, since the integrand there is $\nu(1)^2+\nu_x(1)$
when $\nu(1)\le1$ and
$\nu(\{x\})^2\le\nu(1)^2\le2[\nu(\{x\})^2+\nu_x(1)]$.

For $\nu(1)>1$, the integrand in the moment condition~\cite[(2.28)]{LiBook}
is $\nu(1)+\nu_x(1)$, which lies between $\nu(1)$ and $2\nu(1)$.
The condition on these measures is therefore equivalent to
\[
 \sup_{x\in E}\int_{\{\nu(1)>1\}}\nu(1)H(x,\dd\nu)<\infty.
\]
We replace this first-moment bound by the uniform bound~\eqref{eq:large-bound}
on the birth rate per unit of population mass.

For $\nu(1)\le1$, write $\nu(f)=\nu(\{x\})f(x)+\nu_x(f)$. Since $e^{-u}$ decreases
with $u$ and $0\le e^{-u}-1+u\le u^2/2$ for $u\ge0$, we have
\[
 -\nu_x(f)\le e^{-\nu(f)}-1+\nu(\{x\})f(x)
          \le \tfrac12\nu(\{x\})^2 f(x)^2 .
\]
By~\eqref{eq:small-bound} the integrand is absolutely integrable over $\{\nu(1)\le1\}$.
For $\nu(1)>1$, the integrand in~\eqref{eq:mechanism} is $e^{-\nu(f)}-1$
and has absolute value at most one. The map $(x,\nu)\mapsto\nu(\{x\})$
is Borel by kernel integration over the diagonal of $E\times E$. It follows that
$\phi(\cdot,f)$ is bounded Borel. The bound on $\nu(1)^2$ above and
\eqref{eq:small-bound}--\eqref{eq:large-bound} imply that $H$ is uniformly
finite on each set $\{1/k<\nu(1)\le1\}$, $k\ge1$, and on $\{\nu(1)>1\}$,
which together cover $M(E)^\circ$.

For $n\in\N:=\{1,2,\ldots\}$, let $\phi_n$ denote~\eqref{eq:mechanism} with $H(x,\dd\nu)$
restricted to $\{\nu(1)\le n\}$. Since the offspring measures of mass greater than one are
uncompensated, the relation between $\phi_n$ and $\phi_1$ is
\begin{equation}\label{eq:cutoff-mechanism}
 \phi_n(x,f)=\phi_1(x,f)-
    \int_{\{1<\nu(1)\le n\}}\bigl(1-e^{-\nu(f)}\bigr)H(x,\dd\nu).
\end{equation}
We use the notation $\phi(h):=\phi(\cdot,h)$ and $\phi_n(h):=\phi_n(\cdot,h)$.

After the drift adjustment in Lemma~\ref{lem:finite-cutoffs}, each $\phi_n$
satisfies the hypotheses of~\cite[Theorems~2.21 and~5.11]{LiBook}.
Write $(Q_t^{(n)})_{t\ge0}$ for the resulting conservative transition semigroup
on $M(E)$ and $V_t^{(n)}f$ for its cumulant, so that
\[
 \int_{M(E)} e^{-\nu(f)}Q_t^{(n)}(\mu,\dd\nu)
   =e^{-\mu(V_t^{(n)}f)}.
\]

To describe the process at explosion, adjoin an absorbing state $\Delta$
and put $M_\Delta(E):=M(E)\cup\{\Delta\}$.
The finite measures form an open subspace with their weak topology. A neighbourhood base at
$\Delta$ is
\[
 \{\Delta\}\cup\{\mu\in M(E):\mu(1)>R\},\qquad R>0.
\]
Thus a sequence of finite measures converges to $\Delta$ exactly when its total masses tend
to infinity.

To see that $M_\Delta(E)$ is Lusin and metrizable, embed $E$ as a Borel
subspace of a compact metric space $K$. As in the proof of~\cite[Theorem~1.16]{LiBook},
extension by zero identifies $M(E)$ homeomorphically with the Borel subset
$\{\lambda\in M(K):\lambda(K\setminus E)=0\}$ of $M(K)$. The one-point
compactification of $M(K)$ is metrizable and induces the above neighbourhoods
at $\Delta$ by~\cite[Theorem~1.14 and Corollary~1.15]{LiBook}. Hence
$M_\Delta(E)$ is a Borel subspace of this compact metric space.

We set $\mu+\Delta=\Delta+\mu=\Delta$ for $\mu\in M_\Delta(E)$ and reserve $0$ for the zero measure.
For a process $X$ absorbed at $\Delta$, write $\zeta:=\inf\{t\ge0:X_t=\Delta\}$, with $\inf\varnothing=\infty$.

\begin{theorem}[Right realization and explosion]\label{thm:realization}
Under~\eqref{eq:small-bound}--\eqref{eq:large-bound} there is a Borel right Markov family
$(X,\Pp_\mu)_{\mu\in M_\Delta(E)}$ with absorbing state $\Delta$. If the spatial motion is
Hunt, then $X$ is Hunt and has c\`adl\`ag paths in the topology of $M_\Delta(E)$.
The process killed at $\zeta$ also has a Borel right realization with an isolated cemetery.
\begin{enumerate}
\item For $\mu\in M(E)$, $t\ge0$ and $f\in B(E)^{++}$, the transition law of $X$ satisfies
\begin{equation}\label{eq:positive-cutoff-transform}
 \E_\mu[e^{-X_t(f)};\ t<\zeta]
   =\lim_{n\to\infty}\exp\{-\mu(V_t^{(n)}f)\}.
\end{equation}
Together with absorption at $\Delta$, \eqref{eq:positive-cutoff-transform}
uniquely determines the transition semigroup of $X$. This semigroup has the
branching property. For $\mu,\nu\in M(E)$, $t\ge0$ and $B\in\mathcal B(M_\Delta(E))$,
\[
 \Pp_{\mu+\nu}(X_t\in B)=(\Pp_\mu\otimes\Pp_\nu)(X_t^1+X_t^2\in B),
\]
where $X^1$ and $X^2$ are the coordinate processes on the product space.
\item For each $\mu\in M(E)$, the following assertions hold $\Pp_\mu$-almost surely.
The lifetime is positive, and $X$ is weakly right continuous with c\`adl\`ag total mass on
$[0,\zeta)$. On $\{\zeta<\infty\}$,
\begin{equation}\label{eq:mass-explosion}
 \lim_{t\uparrow\zeta}X_t(1)=\infty.
\end{equation}
\item For each $\mu\in M(E)$ there is a common realization of $X$ and the
$\phi_n$-superprocesses $X^{(n)}$, $n\ge1$, all started from $\mu$.
On a single event of probability one, $X_t^{(n)}\le X_t^{(n+1)}$ in the
measure order for all $n\ge1$ and $t\ge0$. On this event, for every
$0\le T<\zeta$ there is an integer $n_0=n_0(T,\omega)$ such that
\[
 X_s^{(n)}=X_s,\qquad 0\le s\le T,\quad n\ge n_0.
\]
\end{enumerate}
\end{theorem}

For a finite initial measure, the family construction in Section~\ref{sec:construction}
identifies $\zeta$ with the first accumulation time of births whose offspring mass exceeds one,
with value $\infty$ if there is no finite accumulation. Restricting the transition law to
$M(E)$ gives the subprobability kernel
\[
 Q_t(\mu,B):=\Pp_\mu(X_t\in B,\ t<\zeta),
 \qquad \mu\in M(E),\ B\in\mathcal B(M(E)).
\]
For $f\in B(E)^+$, set $F_f(\lambda):=e^{-\lambda(f)}$ on $M(E)$ and $F_f(\Delta):=0$, including when $f=0$.
By~\cite[Theorem~1.18]{LiBook}, the integrals of $F_f$ for $f\in B(E)^{++}$ determine
the restriction of any probability law on $M_\Delta(E)$ to $M(E)$, and hence also its mass at $\Delta$.
For fixed $n$, the Laplace functional of $X_t^{(n)}$ at $f=\varepsilon1$
tends to one as $\varepsilon\downarrow0$. Taking $n\to\infty$ first
in~\eqref{eq:positive-cutoff-transform} and then $\varepsilon\downarrow0$
gives the probability of no explosion by time $t$,
$\Pp_\mu(t<\zeta)=Q_t(\mu,M(E))$. The event $\{t<\zeta\}$ includes
paths with $X_t=0$.
We call $X$ conservative on finite measures if $\Pp_\mu(t<\zeta)=1$
for every $t\ge0$ and $\mu\in M(E)$.

Li~\cite[Theorem~4.5 and (4.19)--(4.21)]{Li2014} also considered
a restriction to finite measures. His time-inhomogeneous superprocess
takes values in the space of Radon measures on $[0,\infty)$ with the
vague topology. Measures of infinite total mass form an absorbing set,
whereas here a single state $\Delta$ represents explosion. Li obtained
the cumulants of the restricted law by first considering functions with
a strictly positive lower bound and then letting $f+1/n$ decrease to $f$.

Although~\eqref{eq:positive-cutoff-transform} determines $Q_t$ uniquely,
the following equation may have several solutions. For $f\in B(E)^+$,
we ask which solution gives the cumulant of $Q_t$ at $f$.
\begin{equation}\label{eq:mild}
 u_t(x)=P_tf(x)-\int_0^t P_{t-s}\bigl[\phi(\cdot,u_s)\bigr](x)\,\dd s,
 \qquad t\ge0,\ x\in E.
\end{equation}
A solution means a nonnegative jointly Borel function $(t,x)\mapsto u_t(x)$ bounded on $[0,T]\times E$ for each $T<\infty$. All integrals in~\eqref{eq:mild} are pointwise kernel integrals. No strong continuity of $(P_t)$ on $B(E)$ is assumed.
We call~\eqref{eq:mild} the full equation and refer to the equation with
$\phi_n$ in place of $\phi$ as the cutoff equation. The latter has the
unique solution $V_\cdot^{(n)}f$ in this class
by~\cite[Proposition~2.20 and Theorem~2.21]{LiBook}.

To state the uniqueness criterion, we use the common realization constructed
in the proof of Theorem~\ref{thm:realization}\textup{(iii)}. Write $\Pp_\mu$
also for the joint law of $X$ and its truncations started from $\mu\in M(E)$.
By monotonicity, $S_t(f):=\lim_{n\to\infty}X_t^{(n)}(f)$ exists almost surely
in $[0,\infty]$. Before $\zeta$ we have $S_t(f)=X_t(f)$. On $\{\zeta\le t\}$,
$X_t=\Delta$, but the coupled truncations still define $S_t(f)$. In this
case $S_t(1)=\infty$ by Proposition~\ref{prop:explosion}, while $S_t(f)$
may be finite.

\begin{theorem}[Cumulants and extremal solutions]\label{thm:cumulants}
Under the assumptions of Theorem~\ref{thm:realization}, the following statements hold for every $f\in B(E)^+$.
\begin{enumerate}
\item Equation~\eqref{eq:mild} has a least solution $\underline V_\cdot f$ and a greatest solution $V_\cdot f$, in the pointwise order. They satisfy
\begin{equation}\label{eq:extremal-limits}
 \underline V_tf=\lim_{n\to\infty}V_t^{(n)}f,
 \qquad
 V_tf=\lim_{\varepsilon\downarrow0}\underline V_t(f+\varepsilon1).
\end{equation}
The first limit is increasing and the second decreasing. The maps $\underline V_t$ form a semigroup on $B(E)^+$. For $f\in B(E)^{++}$ the solution is unique.
\item For $\mu\in M(E)$ and $t\ge0$, the least and greatest solutions have
the respective probabilistic representations
\begin{equation}\label{eq:laplace}
 \E_\mu[e^{-S_t(f)}]=e^{-\mu(\underline V_tf)},
 \qquad
 \E_\mu[e^{-X_t(f)};\ t<\zeta]=e^{-\mu(V_tf)}.
\end{equation}
Thus $V_tf$ is the cumulant of $Q_t$ at $f$. In particular, $V_0f=f$
and $V_{s+t}f=V_s(V_tf)$.
\item With $e_t:=V_t0$, for every $t\ge0$ and $\mu\in M(E)$ we have
\begin{equation}\label{eq:extremal-gap}
 0\le V_tf-\underline V_tf\le e_t,
 \qquad
 \Pp_\mu(t<\zeta)=e^{-\mu(e_t)}.
\end{equation}
For $x\in E$ and $t\ge0$ we have
\begin{equation}\label{eq:fixed-function-gap}
 e^{-\underline V_tf(x)}-e^{-V_tf(x)}
 =\E_{\delta_x}[e^{-S_t(f)};\ \zeta\le t].
\end{equation}
Thus equation~\eqref{eq:mild} has a unique solution for this $f$ if and only if
$\Pp_{\delta_x}(\zeta\le t,\ S_t(f)<\infty)=0$ for every $x\in E$ and $t>0$.
Consequently, the following statements are equivalent.
\begin{enumerate}[label=\textup{(\alph*)},nosep]
\item $X$ is conservative on finite measures.
\item The zero function is the only solution of~\eqref{eq:mild} with $f=0$.
\item Equation~\eqref{eq:mild} has a unique solution for every $f\in B(E)^+$.
\end{enumerate}
\end{enumerate}
\end{theorem}

Suppressing births of mass greater than $n$ gives cumulants that
increase to the least solution $\underline V_tf$ as $n\to\infty$.
Killing the process at the first such birth gives subprobability
transition kernels whose cumulants decrease to the greatest solution
$V_tf$. See the remark following Proposition~\ref{prop:stopped-paths}.

For a unit mass at $x$, the probability of no explosion by time $t$
determines $e_t(x)=-\log\Pp_{\delta_x}(t<\zeta)$ by~\eqref{eq:extremal-gap}.
For a Borel set $A\subseteq E$, $S_t(\one_A)$ is the limiting mass in $A$.
For $f=\one_A$ only paths with $\zeta\le t$ and $S_t(\one_A)<\infty$ contribute
to~\eqref{eq:fixed-function-gap}. On $E=\N$ we give an example
with $f>0$ and $\inf_E f=0$ in which
$\Pp_{\delta_x}(\zeta\le t,\ S_t(f)<\infty)>0$ for every $x\in\N$
and $t>0$ (Proposition~\ref{prop:separation}).

Under the uniform first-moment bound on large offspring measures, the drift
correction in Lemma~\ref{lem:finite-cutoffs} remains bounded without truncation.
Uniqueness in~\eqref{eq:mild} for every $f\in B(E)^+$ then follows
from~\cite[Proposition~2.20]{LiBook}. In particular, $V_t0=0$, so $X$ is
conservative on finite measures by~\eqref{eq:extremal-gap}, and
the second identity in~\eqref{eq:laplace} recovers the transition semigroup
in~\cite[(2.35)]{LiBook}.

\section{A common construction and the explosion boundary}\label{sec:construction}

We first couple the superprocesses with branching mechanisms $\phi_n$.
Their paths allow us to study the total mass if births of mass greater than
one accumulate in finite time. We then prove that the process absorbed at
explosion is Borel right and is Hunt whenever the spatial motion is Hunt.

\subsection{The family construction and finite truncations}\label{subsec:families}

\begin{lemma}\label{lem:finite-cutoffs}
For every $n\ge1$, the mechanism $\phi_n$ has a conservative Borel right
superprocess on $M(E)$. Its paths are weakly right continuous and its
total mass has left limits. If the spatial motion is Hunt, the
superprocess is Hunt. For the process $Z$ with mechanism $\phi_1$,
write $\E_\mu^{(1)}$ for expectation from initial measure $\mu$. Then
\begin{equation}\label{eq:family-first-moment}
 \E_\mu^{(1)}Z_t(1)\le e^{\beta_0 t}\mu(1),\qquad
 \beta_0:=\norm b+\norm{\eta(\cdot,1)}+A.
\end{equation}
\end{lemma}

\begin{proof}
By the comparison following~\eqref{eq:mechanism}, the contribution of
$\{\nu(1)\le1\}$ to the integral in~\cite[(2.28)]{LiBook} is at most $3A$.
On $\{1<\nu(1)\le n\}$ we have $\nu(1)+\nu_x(1)\le2n$, so the bound for
the truncated kernel is at most $3A+2nL$. Under the convention
in~\cite[(2.29)]{LiBook}, the mass at the parent's location is compensated for
every offspring measure. To obtain $\phi_n$, take the drift coefficient
\[
 b_n(x):=b(x)-\int_{1<\nu(1)\le n}\nu(\{x\})H(x,\dd\nu).
\]
Then $\norm{b_n}\le\norm b+nL$, and the drift correction cancels the added
compensation. The cumulant and transition semigroups are given
by~\cite[Theorem~2.21 and (2.35)]{LiBook}. The Borel right realization and
the Hunt assertion follow from~\cite[Theorem~5.11]{LiBook}. Since the motion
is conservative, applying~\cite[Proposition~5.9]{LiBook} to the constant
function $1$ gives the left limits of the total mass.

For $\phi_1$ the drift is $b_1=b$. By~\cite[(2.31) and Corollary~2.33]{LiBook},
$e^{-c_0t}Z_t(1)$ is a supermartingale, where
\[
 c_0=\sup_x\left\{\eta(x,1)+\int_{\nu(1)\le1}\nu_x(1)H(x,\dd\nu)-b(x)\right\}\le\beta_0 .
\]
Taking expectations gives~\eqref{eq:family-first-moment}.
\end{proof}

Each family evolves with branching mechanism $\phi_1$. Given the path of
the initial family $Z$ started from $\mu$, we generate births of mass greater
than one by placing Poisson marks on $(0,\infty)\times E\times M(E)^\circ$
with intensity
\begin{equation}\label{eq:family-birth-intensity}
 \dd s\,Z_s(\dd x)\one_{\{\nu(1)>1\}}H(x,\dd\nu).
\end{equation}
A mark $(s,x,\nu)$ records a birth when the parent family is of age $s$.
Here $x$ is the location of the parent and $\nu$ is the initial measure
of the new family. The tree records only these births, since $\phi_1$
already accounts for offspring measures of mass at most one.
Conditional on $Z$, the expected number of marks up to age $T$ is at most
$L\int_0^T Z_s(1)\dd s$, which is finite because the total mass is c\`adl\`ag.
The time marginal of the intensity measure is diffuse, so the marks almost
surely occur at distinct ages.

Start the initial family at time zero. Until its first mark the population follows $Z$.
If that mark occurs at $T_1$ with offspring measure $\nu_1$, the population becomes
$Z_{T_1}+\nu_1$. The parent family continues along $Z$. Conditional on $\nu_1$, the
child starts an independent $\phi_1$-superprocess from $\nu_1$ and receives its own
marks. At each subsequent mark we add the offspring measure to the sum of the current
family measures. The existing families continue along their own paths.

To read all the cutoffs from this one construction, assign a type to each family. If a birth is
omitted, its descendants must also be omitted, regardless of their individual masses. Accordingly,
if a family of type $i$ produces a child with initial measure $\nu$, we assign the child type
\[
 j(i,\nu):=\max\{i,\lceil\nu(1)\rceil\}.
\]
Thus a family has type at most $n$ precisely when the root has type at most $n$ and every birth on
the ancestral line has offspring mass at most $n$.

We shall need each finite cutoff for all time, even if the large births of the full population
accumulate. We therefore construct the families by generation. Since several types may be present
at a later time, we allow a general initial vector $y=(y_i)_{i\ge1}$ in $M(E)^{\N}$ with its
product of weak topologies. Each $y_i$ is finite,
but their total mass may be infinite. Write $\Pp_y$ and $\E_y$ for the law of this construction
and its expectation. For a single initial measure in type one we also use $\Pp_\mu,\E_\mu$
when $y=(\mu,0,\ldots)$.

We use Ulam--Harris labels as in~\cite[Section~4.1, pp.~100--101]{LiBook}.
At time zero we start a root $(i)$ of type $i$ from each $y_i\ne0$, independently
for different $i$. A root of zero mass follows the constant zero path and has no marks.
A label $u=(i,k_1,\ldots,k_g)$ belongs to generation $g$.
Write $s_u$ for its birth time, $\iota_u$ for its type and $Z^u_a$ for its measure at age $a$.

List the marks of $u$ in increasing order of age. If its $k$th mark is $(a,x,\nu)$, append $k$ to
$u$ to obtain the label $uk$ of its child. The birth time, type and initial measure of this child
are $s_{uk}=s_u+a$, $\iota_{uk}=j(\iota_u,\nu)$ and $Z^{uk}_0=\nu$. Given the paths and marks of
the parent generation, start the new family paths independently with mechanism $\phi_1$.
Conditional on these paths, give them independent Poisson marks with the respective
intensities~\eqref{eq:family-birth-intensity}. If there is no $k$th mark, there is no child $uk$.
This defines each generation without ordering births from different roots. The generation counts
the marked births on an ancestral line, and the type records which mass cutoffs retain that line.

Each child's initial measure is supplied by its parent's mark, so we need the joint law of a
family path and its marks to depend measurably on that initial measure. Let $\bar E$ be the
compact metrizable Ray--Knight completion of the motion. The $\phi_1$-superprocess
has a version with paths that are right continuous with left limits in $M(\bar E)$.
Almost surely these paths take values in $M(E)$ at all times and are right continuous
there in the original weak topology~\cite[Section~5.1, Theorem~5.7 and the paragraph preceding Theorem~5.11]{LiBook}.
On the Skorokhod space $D([0,\infty),M(\bar E))$, the path law depends
measurably on the initial measure, first on cylinders by the transition
kernels and then on the path $\sigma$-field. Since the Ray and original
topologies on $E$ have the same Borel sets~\cite[Proposition~A.31]{LiBook},
extension by zero gives a Borel injection of $M(E)$ into $M(\bar E)$ with
Borel image. Extend its Borel inverse by the zero measure off the image.

The two path properties above hold also under the induced laws on the
Skorokhod space. Indeed, the set of paths leaving the image is the projection
of the Borel set of pairs $(w,t)$ for which $w(t)$ lies outside it. Failure
of right continuity after applying the extended inverse is likewise detected
by a time $t$ and a sequence $t_j\downarrow t$, since evaluation is jointly
Borel in the path and time. Both exceptional sets are therefore analytic,
hence universally measurable, and have probability zero by the realization
just cited. The extended inverse makes~\eqref{eq:family-birth-intensity}
measurable in the path. The conditional Poisson law is thus a Borel kernel,
and the marks can be enumerated measurably in order of age. Iterating these
kernels over generations gives the required law for every $y$.

At calendar time $t$, sum the measures of the families of type $i$ born by that time to obtain
\[
 Y_i(t):=\sum_{\substack{u:\,s_u\le t\\ \iota_u=i}} Z^u_{t-s_u}.
\]
Write $Y:=(Y_i)_{i\ge1}$. For $n\ge1$ put $Y^{[n]}:=(Y_1,\ldots,Y_n)$ and $X_t^{(n)}:=\sum_{i\le n}Y_i(t)$.
Identify each vector $Y_t^{[n]}$ with a measure on $E_n:=E\times\{1,\ldots,n\}$, and write
$f_i(x):=f(x,i)$ and $\boldsymbol f:=(f_1,\ldots,f_n)$ for $f\in B(E_n)^+$.
Let $\mathcal H_t$ record the families born by $t$, their paths up to their current ages and
their marks up to those ages. For a family of type $i\le n$, a mark $(a,x,\nu)$ contributes
a child to $Y^{[n]}$ precisely when $\nu(1)\le n$.
No family of type greater than $n$ can have descendants among the first
$n$ types. The history $\mathcal H_t$ also distinguishes the individual
families within each type. We show that for $h\ge0$ the conditional law
of $Y^{[n]}_{t+h}$ given $\mathcal H_t$ depends only on $Y^{[n]}_t$.

\begin{proposition}\label{prop:typed}
Almost surely $Y_i(t)$ is finite for every $i$ and $t$. For each $n\ge1$,
$Y^{[n]}$ is Markov with respect to $(\mathcal H_t)$. Its transition semigroup
is that of a superprocess on $E_n$ whose offspring kernel satisfies the moment
condition in~\cite[(2.28)]{LiBook}. The spatial motion has transition operators
$f\mapsto(P_tf_1,\ldots,P_tf_n)$ and the branching mechanism is
\begin{equation}\label{eq:typed-mechanism}
 \Phi_i^{[n]}(\boldsymbol f)(x)
 :=\phi_1(x,f_i)-\int_{1<\nu(1)\le n}
       \bigl(1-e^{-\nu(f_{j(i,\nu)})}\bigr)H(x,\dd\nu).
\end{equation}
The sum $X^{(n)}$ has the transition semigroup of the $\phi_n$-superprocess with initial measure
$\sum_{i\le n}y_i$. Almost surely $X_t^{(n)}\le X_t^{(n+1)}$ in the measure order for every $n$ and $t$.
\end{proposition}

\begin{proof}
Fix $n$. Since types never decrease along a line of descent, only the first $n$ roots
can contribute to the first $n$ types. Write $r_n:=\sum_{i\le n}y_i(1)$ and let $m_g(t)$ be the expected mass at $t$
of retained families in generation $g$. The mean mass of retained offspring born per unit time and per unit of parental mass is
bounded by $K_n:=\sup_x\int_{1<\nu(1)\le n}\nu(1)H(x,\dd\nu)\le nL$.
A family born from $\nu$ at time $s$ has expected mass at most
$e^{\beta_0(t-s)}\nu(1)$ at time $t$. Integration against~\eqref{eq:family-birth-intensity} gives
\[
 m_0(t)\le r_ne^{\beta_0 t},\qquad
 m_{g+1}(t)\le K_n\int_0^t e^{\beta_0(t-s)}m_g(s)\dd s.
\]
Iteration bounds $m_g(t)$ by $r_n e^{\beta_0 t}(K_nt)^g/g!$. Let $N_n(T)$ count the retained
births in $(0,T]$, excluding the roots. Their rate is at most $L$ per unit of parental mass,
so summation over generations and Tonelli's theorem give
\begin{equation}\label{eq:finite-family-count}
 \E_y N_n(T)\le Lr_n\int_0^T e^{(\beta_0+K_n)s}\dd s<\infty.
\end{equation}
Taking the intersection over integers $n,T$ shows that, almost surely, each coordinate on a
bounded time interval is a finite sum of family paths, extended by zero before birth. It is
weakly right continuous and its total mass is c\`adl\`ag. Summation over types gives the
asserted order for all times.

We identify the finite-type law by comparing the family sums with the superprocess on $E_n$.
Give each type the original spatial motion. At $(x,i)$ take $b(x),c(x)$ and let $\eta$ act
within type $i$.
Place each offspring measure $\nu$ of mass at most one in type $i$, and each of mass in
$(1,n]$ in type $j(i,\nu)$. As in Lemma~\ref{lem:finite-cutoffs}, the integral
in~\cite[(2.28)]{LiBook} is bounded by $3A+2nL$. Under the compensation
convention in~\cite[(2.29)]{LiBook}, the drift at $(x,i)$ is
$b(x)-\int_{1<\nu(1)\le i}\nu(\{x\})H(x,\dd\nu)$, since a large birth
contributes mass at $(x,i)$ only when its type remains $i$. The resulting
mechanism is~\eqref{eq:typed-mechanism}. By~\cite[Theorem~6.4]{LiBook},
the associated superprocess admits a Borel right realization on $M(E_n)$,
which is homeomorphic to $M(E)^n$. If the spatial motion is Hunt, so is
the type-preserving motion, and its superprocess is Hunt by~\cite[Theorem~5.11]{LiBook}.

Fix $f_1,\ldots,f_n\in B(E)^+$ and let $v_i(t,x)$ be the cumulant of this superprocess at
$(x,i)$ for the function $f(x,i)=f_i(x)$. Start the tree from a single root of type
$i\le n$ with initial measure $\mu$. We show that the Laplace transform of
$Y_t^{[n]}$ at $\boldsymbol f$ is $e^{-\mu(v_i(t))}$. Put
\[
 B_i(r,x):=\int_{1<\nu(1)\le n}\bigl(1-e^{-\nu(v_{j(i,\nu)}(r))}\bigr)H(x,\dd\nu).
\]
For fixed $t$, the $i$th cumulant equation~\cite[(6.14)]{LiBook} says that $v_i(t-s)$ solves
the backward equation for $\phi_1$ with terminal function $f_i$ at $t$ and occupation weight
$B_i(t-s,\cdot)$ at $s$. This weight is Borel and bounded by $L$. The joint
Laplace transform formula in~\cite[Theorem~5.16]{LiBook} therefore gives
\begin{equation}\label{eq:generation-laplace}
 e^{-\mu(v_i(t))}
 =\E_\mu^{(1)}\exp\left\{-Z_t(f_i)-\int_0^t Z_s(B_i(t-s,\cdot))\dd s\right\}.
\end{equation}

Conditional on $Z$, the Poisson exponential formula writes the occupation factor
in~\eqref{eq:generation-laplace} as the expected product of $e^{-\nu(v_{j(i,\nu)}(t-s))}$
over the root's retained marks $(s,x,\nu)$ by $t$. Each such factor is the left side of~\eqref{eq:generation-laplace}
for the child, with $t-s$ units of time remaining. Apply the identity to these children and
then to successive generations, conditioning each time on the preceding generations.
After $g$ steps each retained family born by $t$ in a generation strictly less
than $g$ contributes its terminal factor $e^{-Z^u_{t-s_u}(f_{\iota_u})}$.
Families in generation $g$ still contribute the factors from their birth
measures. By~\eqref{eq:finite-family-count}, for all sufficiently large $g$
there are no such families left to expand, almost surely. All products are bounded by one, so
bounded convergence gives the transform of the family sums at $t$ as $e^{-\mu(v_i(t))}$.
For several retained roots their transforms multiply by independence.

This identifies the law at a single time. To find the law of $Y_{t+h}^{[n]}$
given $\mathcal H_t$, we condition first on $\mathcal H_t^{[m]}$ for $m\ge n$
and then let $m\to\infty$ with $n$ fixed. Here $\mathcal H_t^{[m]}$ records
the families of types $1,\ldots,m$ born by $t$ and their paths and marks up
to their current ages. By~\eqref{eq:finite-family-count}, only finitely many
such families have been born by $t$. For each such family $u$, its ancestral
history determines its birth time $s_u$ and initial measure. Given this history and $Z^u$,
the law of its marks up to age $t-s_u$ depends only on its path up to that age. Given its
initial measure, a child's path is sampled independently of its ancestors. The Markov property
therefore gives the continuation of $u$ from $Z^u_{t-s_u}$, with Poisson marks conditional
on the continuing path.

Given $\mathcal H_t^{[m]}$, each observed family contributes its continuation and the subtrees
started at its marks after $t$. Children already born by $t$ contribute separately. This assigns
each new family to its most recent ancestor born by $t$. The continuations are conditionally
independent. Families of type greater than $n$ cannot contribute to the first $n$ types.
Applying the single-root formula to the current family measures and multiplying gives the
same conditional transform for every $m\ge n$. Each family has finite type, so the increasing
histories $\mathcal H_t^{[m]}$ generate $\mathcal H_t$. By upward convergence of conditional
expectations,
\begin{equation}\label{eq:prefix-autonomy}
 \E_y\left[\left.e^{-\sum_{i\le n}Y_i(t+h)(f_i)}
                  \right|\mathcal H_t\right]
 =e^{-\sum_{i\le n}Y_i(t)(v_i(h))}.
\end{equation}
This identifies the transition law in the revealed history and hence the law of the
right-continuous finite vector on its natural path space.

Finally, testing all types with the same $f$ gives the Laplace transform of their sum
$X^{(n)}$. Since $\Phi_i^{[n]}(f,\ldots,f)=\phi_n(f)$, uniqueness of the finite system gives
$v_i(t)=V_t^{(n)}f$ for every $i$. Substitution in~\eqref{eq:prefix-autonomy} identifies the
transitions of $X^{(n)}$ with those of the $\phi_n$-superprocess.
\end{proof}

\subsection{Accumulation of births and divergence of the total mass}

The estimate~\eqref{eq:finite-family-count} depends on the first-moment
bound $K_n$, which may tend to infinity with $n$. It therefore does not
exclude an accumulation of births in finite time in the full population.

For the tree started from a single root of type one with initial measure $\mu$,
list the marked births in chronological order up to their first accumulation time.
Write $T_0:=0$ and let $Z^0$ denote the root path. After the first $k$ births,
each family $j\le k$ contributes its marks at times $T_j+a$, where $a$ is its age.
Let $T_{k+1}$ be the earliest such time after $T_k$, setting $T_{k+1}=\infty$ if there is none.
The marks of these finitely many families are locally finite. Conditional on a new family's path
and the families previously sampled, its marks avoid their marked calendar times by the diffuse
time marginal in~\eqref{eq:family-birth-intensity}. Thus finite birth times are almost surely
distinct. At $T_j<\infty$, $j\ge1$, write $(x_j,\nu_j)$ for the location of the parent and the
offspring measure, and $Z^j$ for the path already assigned to this child. The total measure is
\[
 \begin{aligned}
  X_t&=\sum_{j=0}^k Z^j_{t-T_j} &&(T_k\le t<T_{k+1}),\\
  X_{T_{k+1}}&=\sum_{j=0}^k Z^j_{T_{k+1}-T_j}+\nu_{k+1} &&(T_{k+1}<\infty).
 \end{aligned}
\]
If the list ends, give all subsequent $T_j$ the value $\infty$. The lifetime of this
chronological construction is
\begin{equation}\label{eq:lifetime-construction}
 \zeta:=\lim_{k\to\infty}T_k.
\end{equation}
We put $X_t=\Delta$ for $t\ge\zeta$.
The first birth time is positive almost surely, so $\zeta>0$. For $T<\zeta$ the chronological
construction lists all births by $T$, since the first missing birth on any ancestral line would
have been available as a mark of an already listed parent. There are only finitely many such
births. Taking $n_0$ to be the largest type among their families and the root gives
\begin{equation}\label{eq:eventual-equality}
 X_t^{(n)}=X_t\quad(0\le t\le T,\ n\ge n_0).
\end{equation}
Thus $X$ is weakly right continuous and its total mass has left limits on $[0,\zeta)$.
For $n\ge1$ let $\kappa_n$ be the first birth time before $\zeta$ at which the offspring
measure has mass greater than $n$, with $\kappa_n=\infty$ if there is no such birth.
For stopping times we use the usual augmentation of the revealed family filtration under the given initial law.

\begin{lemma}\label{lem:first-omitted-birth}
For every $n\ge1$,
\begin{equation}\label{eq:first-omitted-mark}
 X_s^{(n)}=X_s\quad\text{for }0\le s<\kappa_n\wedge\zeta.
\end{equation}
On $\{\zeta<\infty\}$, one has $\kappa_n<\zeta$ for every $n$.
\end{lemma}

\begin{proof}
Before $\kappa_n\wedge\zeta$ every family born has type at most $n$, which gives~\eqref{eq:first-omitted-mark}.
If $\zeta<\infty$ and $\kappa_n=\infty$, all infinitely many births approaching $\zeta$
would belong to the first $n$ types, contrary to~\eqref{eq:finite-family-count}.
\end{proof}

On $\{\zeta<\infty\}$, Lemma~\ref{lem:first-omitted-birth} gives $\kappa_n<\zeta$ for every $n$.
The offspring measure at $\kappa_n$ alone has mass greater than $n$, so $X_{\kappa_n}(1)>n$.
To prove that $X_t(1)\to\infty$ as $t\uparrow\zeta$, we use the ordering of
the truncations and a bound, uniform in $n$, on the probability of a return
from high mass to a fixed lower level.

Set
\[
 D:=\norm c+\frac12\sup_x\int_{\nu(1)\le1}\nu(1)^2H(x,\dd\nu).
\]
Here $D$ is finite by~\eqref{eq:small-bound}. For $q>0$ let $w_t(q)$ solve
\begin{equation}\label{eq:barrier-flow}
 w'_t=-\norm b\,w_t-Dw_t^2,\qquad w_0=q>0.
\end{equation}
Its solution is positive at finite times, is nonincreasing in $t$, and satisfies
$w_s(w_t(q))=w_{s+t}(q)$.

\begin{lemma}\label{lem:barrier}
For $q>0$ and $t\ge0$, the cutoff cumulants satisfy
\begin{equation}\label{eq:barrier-cumulant}
 V_t^{(n)}(q1)\ge w_t(q)1\qquad(n\ge1).
\end{equation}
For every $n\ge1$, $R,K,T,q>0$ and initial vector $y$,
\begin{equation}\label{eq:downcrossing}
 \Pp_y\{\text{some }0\le r\le s\le T:
                X_r^{(n)}(1)>R,\ X_s^{(n)}(1)<K\}
 \le \exp\{qK-w_T(q)R\}.
\end{equation}
\end{lemma}

\begin{proof}
By the upper bound for the small-mass integrand following~\eqref{eq:mechanism}, and since the large-mass integral
and $-\eta(x,h)$ are nonpositive, $\phi_n(x,h)\le \norm b\,h(x)+Dh(x)^2$ for $h\in B(E)^+$.
The expression on the right is a local branching mechanism whose cumulant from $q1$ is $w_t(q)1$, since $P_t1=1$.
Both mechanisms satisfy the moment condition in~\cite[(2.28)]{LiBook}, so
the comparison theorem~\cite[Theorem~5.28]{LiBook} gives~\eqref{eq:barrier-cumulant}.

For fixed $T,q$, set
\[
 W_t:=\exp\{-w_{T-t}(q)X_t^{(n)}(1)\},\qquad 0\le t\le T.
\]
Apply the conditional Laplace formula~\eqref{eq:prefix-autonomy} to $X^{(n)}$ with the constant
test function $w_{T-t}(q)1$. For $0\le s\le t\le T$, inequality~\eqref{eq:barrier-cumulant}
and the flow identity give
\[
 \E_y[W_t\mid\mathcal H_s]
 =\exp\{-X_s^{(n)}(V_{t-s}^{(n)}(w_{T-t}(q)1))\}
 \le \exp\{-w_{T-s}(q)X_s^{(n)}(1)\}=W_s.
\]
Thus $W$ is a bounded right-continuous supermartingale in the revealed family filtration and
remains so in its usual augmentation. Let $\rho:=\inf\{r\in[0,T]:X_r^{(n)}(1)>R\}$,
with $\inf\varnothing=\infty$. On $\{\rho\le T\}$, right continuity gives
$X_\rho^{(n)}(1)\ge R$, so $W_\rho\le e^{-w_T(q)R}$.
At any $s\in[\rho,T]$ with $X_s^{(n)}(1)<K$, we have $W_s>e^{-qK}$, since
$w_{T-s}(q)\le q$. The conditional maximal
inequality for a nonnegative supermartingale gives
\eqref{eq:downcrossing}.
\end{proof}

For $R>0$ let $\sigma_R:=\inf\{s<\zeta:X_s(1)>R\}$, with $\inf\varnothing=\infty$.
By right continuity before $\zeta$, $\{\sigma_R<t\}$ occurs precisely when
$X_q$ is a finite measure of mass greater than $R$ for some rational
$q\in[0,t)$. Thus $\sigma_R$
is a stopping time for the usual augmentation of the natural filtration of $X$.

\begin{proposition}\label{prop:explosion}
For $y=(\mu,0,\ldots)$, almost surely
\begin{equation}\label{eq:explosion-and-persistence}
 \lim_{t\uparrow\zeta}X_t(1)=\infty\quad\text{if }\zeta<\infty,
 \qquad
 \sum_{i\ge1}Y_i(t)(1)=\infty\quad\text{for every finite }t\ge\zeta.
\end{equation}
More precisely, for every $K,T<\infty$, on $\{\zeta\le T\}$ there
are $0\le r<\zeta$ and $n_0<\infty$ such that
\begin{equation}\label{eq:persistent-mass}
 X_s^{(n)}(1)\ge K\quad(r\le s\le T,\ n\ge n_0).
\end{equation}
As $R\to\infty$, $\sigma_R\uparrow\zeta$, with $\sigma_R<\zeta$ on $\{\zeta<\infty\}$.
In particular, $\zeta$ is predictable in the usual augmentation of the
natural filtration of $X$, with announcing sequence $(\sigma_n\wedge n)_{n\ge1}$.
\end{proposition}

\begin{proof}
Fix positive integers $K,T$ and $q>0$. Let $A_{K,T}$ be the event that
$\zeta\le T$ but \eqref{eq:persistent-mass} fails. For measurability, we may
increase $r$ to a rational time below $\zeta$ and, by right continuity,
test the bound at rational times in $[r,T]$ and at $T$.
For $R>K$, let $D_n$ denote the downcrossing event in~\eqref{eq:downcrossing}.
Take an integer $\ell>R$. On $A_{K,T}$ the time $r=\kappa_\ell$ satisfies $r<\zeta$ and $X_r(1)>R$.
By~\eqref{eq:eventual-equality},
$X_r^{(n)}(1)>R$ for every sufficiently large $n$. If $X_s^{(n)}(1)\ge K$ throughout
$[r,T]$ for one such $n$, the ordering of the truncations would give $X_s^{(m)}(1)\ge K$
throughout $[r,T]$ for every $m\ge n$, contrary to the definition of $A_{K,T}$.
Thus $A_{K,T}\subseteq\liminf_{n\to\infty}D_n$ up to a null set.
Fatou's lemma and~\eqref{eq:downcrossing} give
\[
 \Pp_\mu(A_{K,T})\le\liminf_{n\to\infty}\Pp_\mu(D_n)
                  \le e^{qK-w_T(q)R}.
\]
Letting $R\to\infty$ proves~\eqref{eq:persistent-mass}.

Take the intersection over positive integers $K,T$. Before $\zeta$, $X_s$ dominates every
$X_s^{(n)}$, so~\eqref{eq:persistent-mass} implies $X_s(1)\to\infty$ as $s\uparrow\zeta$ on
$\{\zeta<\infty\}$. From $\zeta$ onward, the same estimate gives
$\lim_nX_s^{(n)}(1)=\sum_iY_i(s)(1)=\infty$ simultaneously at every finite $s\ge\zeta$, including
the lifetime itself. Local boundedness before $\zeta$ and divergence at a finite $\zeta$ imply
$\sigma_R\uparrow\zeta$, with $\sigma_R<\zeta$ whenever $\zeta<\infty$.
Thus $\sigma_n\wedge n$ increases to $\zeta$ and is strictly less than
$\zeta$ for every $n$, even when $\zeta=\infty$.
\end{proof}

\subsection{The type process and its projection}

For the initial vector $(\mu,0,\ldots)$,
Propositions~\ref{prop:typed} and~\ref{prop:explosion} show that each $Y_i(t)$ is
a finite measure, yet $\sum_iY_i(t)(1)=\infty$ at every finite $t\ge\zeta$.
For types indexed by $\N$, the multitype realization theorem
in~\cite[Theorem~6.4]{LiBook} uses $M(E\times\N)$ as its state space.
This space contains only vectors of finite total mass. We therefore establish
the right process property of $Y$ on $M(E)^{\N}$ with the product topology.

Fix an initial distribution $\Lambda$ on $M(E)^{\N}$ and write $\E_\Lambda$
for expectation under the corresponding law of $Y$. Let $\mathcal G$ and
$\mathcal F^{[n]}$ be the usual augmentations of the natural filtrations of
$Y$ and $Y^{[n]}$, respectively. Since $Y^{[n]}$ consists of the first $n$
coordinates of $Y$, we have $\mathcal F_t^{[n]}\subseteq\mathcal G_t$ for
every $t\ge0$.

We say that $\mathcal F^{[n]}$ is \emph{immersed} in $\mathcal G$ under
this law if every $\mathcal F^{[n]}$-martingale is also a
$\mathcal G$-martingale. Equivalently, for every $t\ge0$ and every bounded
random variable $W$ measurable with respect to
$\mathcal F_\infty^{[n]}:=\sigma(\bigcup_{s\ge0}\mathcal F_s^{[n]})$,
\begin{equation}\label{eq:prefix-immersion}
 \E_\Lambda[W\mid\mathcal G_t]
 =\E_\Lambda[W\mid\mathcal F_t^{[n]}]\quad\text{almost surely}.
\end{equation}
Indeed, under immersion, $M_s:=\E_\Lambda[W\mid\mathcal F_s^{[n]}]$ is a
$\mathcal G$-martingale. Letting $s\to\infty$ through the integers in
$\E_\Lambda[M_s\mid\mathcal G_t]=M_t$ gives~\eqref{eq:prefix-immersion},
since $M_s\to W$ in $L^1$. Conversely, \eqref{eq:prefix-immersion} extends
to integrable $W$ by truncation. Taking $W=M_s$ for any
$\mathcal F^{[n]}$-martingale $M$ and $s\ge t$ gives
$\E_\Lambda[M_s\mid\mathcal G_t]=M_t$.

Thus immersion means that observing the other types up to time $t$ does
not change the conditional law of the future of $Y^{[n]}$ given its
history up to $t$. When the spatial motion is Hunt, we use immersion
to establish the quasi-left-continuity of $Y^{[n]}$ at stopping times
that may depend on all the types.

\begin{proposition}\label{prop:product-right}
The process $Y$ is a conservative Borel right process on $M(E)^{\N}$ for every
coordinatewise finite initial vector. For every $n\ge1$, $\mathcal G$-stopping time $S$ and
$h\ge0$, the conditional law of $Y^{[n]}_{S+h}$ given $\mathcal G_S$ on $\{S<\infty\}$
is the time-$h$ transition law of Proposition~\ref{prop:typed} from $Y^{[n]}_S$.
Under each initial law, $\mathcal F^{[n]}$ is immersed in $\mathcal G$ for every $n\ge1$.
\end{proposition}

\begin{proof}
Write $\pi_n y:=(y_1,\ldots,y_n)$. By Proposition~\ref{prop:typed},
the law of $Y_t^{[n]}$ from $y$ is the finite-type transition law from
$\pi_n y$, hence is Borel in $y$. A monotone class argument on cylinders
gives a Borel transition kernel $Q_t^Y$ on the product. By
\eqref{eq:prefix-autonomy}, the conditional law of the first $n$ coordinates
at $t+h$ given $\mathcal H_t$ is their transition law from $Y_t^{[n]}$.
The same argument followed by conditioning on $\sigma(Y_s:s\le t)$ gives
the Markov property of $Y$ in its unaugmented natural filtration.

The law of $Y$ depends measurably on $y$ on cylinder sets and hence on
the coordinate $\sigma$-field. Under the mixture of these laws with initial
distribution $\Lambda$, $Y$ is Markov, with right-continuous
paths in the product topology since each coordinate is right continuous.
Each $Y^{[n]}$ realizes the Borel right semigroup of Proposition~\ref{prop:typed}
with initial distribution $\Lambda\circ\pi_n^{-1}$. It is therefore a right
process in its augmented natural filtration by~\cite[Theorem~A.34]{LiBook}.

To apply the right process criterion to $Y$, equip $M(E)$ with a compatible
metric $d\le1$ and the product with
\[
 d_\times(y,z):=\sum_{i\ge1}2^{-i}d(y_i,z_i).
\]
For $F$ bounded and uniformly continuous with respect to $d_\times$, set
$\widetilde F_n(z):=F(z_1,\ldots,z_n,0,\ldots)$ for $z\in M(E)^n$
and put $F_n:=\widetilde F_n\circ\pi_n$. The product metric gives
$\norm{F_n-F}\to0$. For $\alpha>0$, let
$U_Y^\alpha F:=\int_0^\infty e^{-\alpha t}Q_t^YF\dd t$, and let
$U_{Y^{[n]}}^\alpha$ denote the resolvent of $Y^{[n]}$.
By~\eqref{eq:prefix-autonomy},
\[
 U_Y^\alpha F_n(y)
 =U_{Y^{[n]}}^\alpha\widetilde F_n(\pi_ny),\qquad
 \norm{U_Y^\alpha F_n-U_Y^\alpha F}
 \le\alpha^{-1}\norm{F_n-F}.
\]
For fixed $F$ and $\alpha$, the criterion in~\cite[Theorem~A.16(2)]{LiBook}
applied to $Y^{[n]}$ gives right continuity of $t\mapsto U_Y^\alpha F_n(Y_t)$
almost surely, simultaneously for all $n$. Its uniform limit
$t\mapsto U_Y^\alpha F(Y_t)$ is therefore right continuous. Since $\Lambda$
was arbitrary, the same criterion and~\cite[Corollary~A.17]{LiBook} show
that $Y$ is Borel right in its augmented natural filtration.

Let $S$ be a $\mathcal G$-stopping time. For $h\ge0$ and bounded Borel $g$ on $M(E)^n$, the strong Markov property gives
$Q_h^Y(g\circ\pi_n)(Y_S)$ as the conditional expectation of $g(Y^{[n]}_{S+h})$
given $\mathcal G_S$ on $\{S<\infty\}$. By Proposition~\ref{prop:typed}, this is the
integral of $g$ against the time-$h$ transition law of the finite-type process started
from $Y^{[n]}_S$.

To prove~\eqref{eq:prefix-immersion}, first take $W$ to be a product of
bounded Borel functions of $Y^{[n]}$ at finitely many times. The factors
from times up to $t$ are measurable in both filtrations. For the future factors, successive
conditioning uses the same finite-type transition kernels in both filtrations, by the conditional
law just proved. The two sides therefore agree. A monotone class argument and completion give
\eqref{eq:prefix-immersion} for every bounded $\mathcal F_\infty^{[n]}$-measurable $W$.
This proves immersion.
\end{proof}

To recover the total measure from the type vector, define $J:M(E)^{\N}\to M_\Delta(E)$ by
\begin{equation}\label{eq:sum-projection}
 J(y):=
 \begin{cases}
   \displaystyle\sum_i y_i,&\displaystyle\sum_i y_i(1)<\infty,\\
   \Delta,&\displaystyle\sum_i y_i(1)=\infty.
 \end{cases}
\end{equation}
The issue is whether two initial vectors with the same image under $J$ give the same
transition law for the total measure. This includes initial vectors of infinite total mass.

\begin{proposition}[Common truncations and the absorbed process]\label{prop:projection}
The process $X$ absorbed at $\zeta$ is a Borel right Markov family on $M_\Delta(E)$ and is
also Borel right with an isolated cemetery. For $\mu\in M(E)$ it can be realized from
$y=(\mu,0,\ldots)$ together with all the ordered truncations of Proposition~\ref{prop:typed}.
On a single event of probability one, for each $0\le T<\zeta$ there is an $n_0$ for which
\eqref{eq:eventual-equality} holds, and $X_t^{(n)}(1)\uparrow\infty$ for every finite $t\ge\zeta$.
On the same event, for every finite $T\ge0$ and every metric $d$ compatible
with the topology at explosion on $M_\Delta(E)$,
\begin{equation}\label{eq:uniform-path-convergence}
 \lim_{n\to\infty}\sup_{0\le t\le T}d(X_t^{(n)},X_t)=0.
\end{equation}
\end{proposition}

\begin{proof}
Each partial sum $y\mapsto\sum_{i\le n}y_i$ is continuous from $M(E)^{\N}$
to $M_\Delta(E)$. If $\sum_i y_i(1)<\infty$, the partial sums converge to
$J(y)$ in total variation. Otherwise they converge to $\Delta$ by the
definition of the topology at explosion. Hence $J$ is Borel.
The vector $(\mu,0,\ldots)$ maps to $\mu$, and $(\delta_x,\delta_x,\ldots)$ maps
to $\Delta$ for any $x\in E$.

For fixed $x\in E$, the vectors with $\delta_x$ in coordinate $m$
and zero elsewhere converge to zero as $m\to\infty$. Their images
under $J$ are all $\delta_x$, so $J$ is discontinuous at zero.
To compare the laws of $J(Y_t)$ from different initial vectors, take $f\in B(E)^{++}$.
The variables $e^{-X_t^{(n)}(f)}$ converge to $F_f(J(Y_t))$.
Indeed, where the coordinate masses have infinite sum, $X_t^{(n)}(f)\ge(\inf_E f)X_t^{(n)}(1)\to\infty$.
Writing $\mu_n:=\sum_{i\le n}y_i$ and using the $\phi_n$ transition law of $X^{(n)}$, bounded
convergence gives
\begin{equation}\label{eq:all-state-laplace}
 Q_t^Y(F_f\circ J)(y)
   =\lim_{n\to\infty}e^{-\mu_n(V_t^{(n)}f)}.
\end{equation}
The order of the cutoffs started from $(\delta_x,0,\ldots)$ shows that $V_t^{(n)}f$ increases with
$n$. If $\mu:=\sum_i y_i$ is finite, apply monotone convergence to
$\one_{\{i\le n\}}V_t^{(n)}f(x)$ under the measure that gives mass $y_i(\dd x)$ to coordinate $i$.
This gives
\[
 \lim_n\mu_n(V_t^{(n)}f)
       =\mu\left(\lim_n V_t^{(n)}f\right).
\]
Thus \eqref{eq:all-state-laplace} depends only on $\mu$. If the initial total mass is infinite,
monotonicity in $f$ and Lemma~\ref{lem:barrier} give
$V_t^{(n)}f\ge w_t(\inf_E f)1$, so the right side of
\eqref{eq:all-state-laplace} is zero. The projected law from every such vector is therefore
concentrated at $\Delta$ at this fixed time.

For finite $\mu$ and Borel $B\subseteq M_\Delta(E)$ set
$Q_t^\Delta(\mu,B):=Q_t^Y((\mu,0,\ldots),J^{-1}(B))$, and put
$Q_t^\Delta(\Delta,\cdot):=\delta_\Delta$.
This is a Borel probability kernel. The determining class $\{F_f:f\in B(E)^{++}\}$ of
Section~\ref{sec:setup} now gives
\begin{equation}\label{eq:fiber-kernel-identity}
 Q_t^Y(F\circ J)=(Q_t^\Delta F)\circ J,
       \qquad F\in B(M_\Delta(E)).
\end{equation}
Since $J$ is onto, applying~\eqref{eq:fiber-kernel-identity} at two successive times gives
the semigroup identity for $Q^\Delta$.

For any initial distribution on $M(E)$, sample $\mu$ with this distribution
and start $Y$ from $(\mu,0,\ldots)$. Conditional on $\mu$,
Proposition~\ref{prop:explosion} gives $X_t=J(Y_t)$ for all $t\ge0$ almost
surely. The absorbed path $X$ is right continuous both in the topology of
$M_\Delta(E)$ and with an isolated cemetery. For bounded Borel $F$, the
Markov property of $Y$ and~\eqref{eq:fiber-kernel-identity} give
$Q_t^\Delta F(X_s)$ as the conditional expectation of $F(X_{s+t})$ given
the history of $Y$ up to $s$. Conditioning on the history of $X$ gives the
same expression. From $\Delta$ we take the constant path.

To verify the right process property, fix $T>0$ and a bounded
uniformly continuous $F$ on $M_\Delta(E)$. For $0\le s<T$,
\begin{equation}\label{eq:projected-backward-martingale}
 Q_{T-s}^\Delta F(X_s)
       =Q_{T-s}^Y(F\circ J)(Y_s).
\end{equation}
Since $F\circ J$ is bounded Borel and $Y$ is Borel right, the right side
is right continuous in $s$ by~\cite[Theorem~A.16(8)]{LiBook}. Thus $X$
satisfies condition~(7) of the same theorem. This holds for every initial
distribution on $M_\Delta(E)$, since on $\{X_0=\Delta\}$ the path is constant.
By~\cite[Theorem~A.16 and Corollary~A.17]{LiBook}, $X$ is Borel right in its
usual natural filtration. For an isolated cemetery the Borel sets are the
same and the paths remain right continuous. Applying
\eqref{eq:projected-backward-martingale} to the bounded uniformly continuous
functions for this topology gives the right process property there as well.

It remains to prove~\eqref{eq:uniform-path-convergence} in the topology of $M_\Delta(E)$.
Fix a path on the common event in~\eqref{eq:eventual-equality} and~\eqref{eq:persistent-mass}.
Let $d$ be any compatible metric and $T<\infty$. If $T<\zeta$, the paths eventually agree
throughout $[0,T]$. Suppose $\zeta\le T$. Given $\varepsilon>0$, choose an integer $R$ large
enough that $\lambda(1)\ge R$ implies $d(\lambda,\Delta)<\varepsilon/2$. By
\eqref{eq:persistent-mass}, applied with an integer terminal time at least $T$, there is $r<\zeta$
such that $X_s^{(n)}(1)\ge R$ on $[r,T]$ for all sufficiently large $n$. On this interval
$X_s$ dominates $X_s^{(n)}$ before $\zeta$ and equals $\Delta$ thereafter. Hence
$d(X_s^{(n)},X_s)<\varepsilon$ on $[r,T]$. On $[0,r]$ the paths eventually agree. This argument
holds on the chosen event for every $T$ and $d$.
\end{proof}

\subsection{Hunt spatial motion}

We first use the immersion in Proposition~\ref{prop:product-right}
to prove that the type process $Y$ is Hunt. Since the projection $J$ need
not be continuous, we pass from the finite sums $X^{(n)}$ to $X=J(Y)$
using uniform convergence on compact time intervals.

\begin{proposition}\label{prop:hunt}
If the spatial motion is Hunt, then $Y$ is Hunt on $M(E)^{\N}$
and the absorbing process $X$ is Hunt on $M_\Delta(E)$.
\end{proposition}

\begin{proof}
Fix an arbitrary initial distribution of $Y$. The type-preserving motion
is Hunt, so $Y^{[n]}$ is Hunt in its usual natural filtration by
Proposition~\ref{prop:typed} and~\cite[Theorem~5.11]{LiBook}. Fix a compatible
metric $d_n$ on $M(E)^n$. For each $z$ in a countable dense subset, the
adapted process $d_n(Y^{[n]},z)$ is c\`adl\`ag and quasi-left-continuous
\cite[Appendix~A.3]{LiBook}. Its jumps on $(0,\infty)$ are exhausted by
strictly positive, totally inaccessible stopping
times~\cite[Proposition~2.35]{Nikeghbali}. For each such time there is a
uniformly integrable martingale starting at zero whose only possible jump
is a unit jump at that time when finite~\cite[Proposition~4.34]{Nikeghbali}.
By immersion~\eqref{eq:prefix-immersion} it remains a uniformly integrable
martingale in the filtration of $Y$. The same two criteria, applied in
reverse order, give quasi-left-continuity of $d_n(Y^{[n]},z)$ in this
filtration. Since the distances to a countable dense set determine convergence
to any given point, $Y^{[n]}$ is quasi-left-continuous there as well.

The paths of $Y$ are c\`adl\`ag in the product topology, since each coordinate has this
property. For stopping times $S_j\uparrow S$ of $Y$, convergence
$Y^{[n]}_{S_j}\to Y^{[n]}_S$ on $\{S<\infty\}$ holds almost surely for all $n$ simultaneously.
This is convergence in the product topology. Hence the Borel right process $Y$ is Hunt.

For any initial distribution on $M(E)$, realize $X=J(Y)$ as in the proof of
Proposition~\ref{prop:projection}. Let $S_j\uparrow S$ be stopping times for
the usual natural filtration of $X$. They are also stopping times for that of
$Y$. For each $n$, quasi-left-continuity of $Y^{[n]}$ in this larger filtration
and continuity of addition give $X^{(n)}_{S_j}\to X^{(n)}_S$ on $\{S<\infty\}$.
This holds simultaneously for all $n$ almost surely. For a compatible
metric $d$ on $M_\Delta(E)$ and each integer $m\ge1$, the triangle
inequality on $\{S\le m\}$ gives
\[
 \limsup_{j\to\infty}d(X_{S_j},X_S)
 \le 2\sup_{0\le r\le m}d(X_r^{(n)},X_r).
\]
By Proposition~\ref{prop:projection} the right side tends to zero as $n\to\infty$. This proves
quasi-left-continuity at every finite $S$, including $S=\zeta$. The constant path from $\Delta$
has the same property. Thus $X$ is Hunt and its paths are c\`adl\`ag in
$M_\Delta(E)$~\cite[Appendix~A.3]{LiBook}.
\end{proof}

\begin{proof}[Proof of Theorem~\ref{thm:realization}]
Proposition~\ref{prop:projection} gives the Borel right realization with either
topology at $\Delta$ and the common realization in~\textup{(iii)} with the
ordered truncations of Proposition~\ref{prop:typed}.
For $y=(\mu,0,\ldots)$, $X=J(Y)$, so~\eqref{eq:all-state-laplace}
gives~\eqref{eq:positive-cutoff-transform}. As noted in Section~\ref{sec:setup},
the functions $F_f$ with $f\in B(E)^{++}$ determine probability laws on
$M_\Delta(E)$. Thus~\eqref{eq:positive-cutoff-transform} determines the
transitions from every finite measure, and $\Delta$ is absorbing.

For each such $f$, the map $\mu\mapsto\exp\{-\mu(V_t^{(n)}f)\}$ is
multiplicative under addition. Passing to the limit in~\eqref{eq:positive-cutoff-transform}
gives
\[
 \E_{\mu+\nu}[F_f(X_t)]=\E_\mu[F_f(X_t)]\,\E_\nu[F_f(X_t)].
\]
Since $F_f(\lambda+\lambda')=F_f(\lambda)F_f(\lambda')$ even when either
measure is replaced by $\Delta$, the product equals the expectation of
$F_f(X_t^1+X_t^2)$ under $\Pp_\mu\otimes\Pp_\nu$. The same determining
class gives the branching property.

The lifetime is positive by~\eqref{eq:lifetime-construction}. Agreement before
$\zeta$ transfers the path regularity of the truncations to $X$ there, and
Proposition~\ref{prop:explosion} gives the mass limit in~\textup{(ii)}.
Proposition~\ref{prop:hunt} gives the Hunt assertion on $M_\Delta(E)$.
\end{proof}

The topology at $\Delta$ matters for quasi-left-continuity at explosion.
For a finite initial measure, $(\sigma_n\wedge n)_{n\ge1}$ announces $\zeta$
by Proposition~\ref{prop:explosion}. If $\Delta$ is isolated, the finite
measures $X_{\sigma_n\wedge n}$ cannot converge to $X_\zeta=\Delta$ on
$\{\zeta<\infty\}$.

\section{Cumulant equations and approximation}\label{sec:cumulants}

On the common realization from $(\mu,0,\ldots)$ in Proposition~\ref{prop:projection},
$S_t(f)=\sum_iY_i(t)(f)$ for every $f\in B(E)^+$.
Consider the Laplace transform
$\E_\mu[\exp\{-X_t^{(n)}(f+\varepsilon1)\}]$.
Letting $\varepsilon\downarrow0$ first and then $n\to\infty$ gives
the first expectation in~\eqref{eq:laplace}. Reversing the order gives
the second, since for fixed $\varepsilon>0$ the integrand tends to
zero on $\{\zeta\le t\}$. We use comparison to show that these two
limits correspond to the least and greatest solutions
of~\eqref{eq:mild}, respectively.

\subsection{Estimates and comparison}

Write $[0,K]:=\{h\in B(E):0\le h\le K\}$ and $b^\pm(x):=\max\{\pm b(x),0\}$. Set
\[
 A_o:=\sup_x\int_{\{\nu(1)\le1\}}\nu_x(1)H(x,\dd\nu)\le A.
\]
For a test function bounded below by $\delta>0$, the factor $e^{-\delta\nu(1)}$ controls
the contribution of large offspring measures to the Lipschitz estimate below.
Watanabe~\cite[Lemma~2.1]{Watanabe} used this observation for strictly positive
continuous functions on a compact state space.

\begin{lemma}\label{lem:mechanism-estimates}
For $K\ge0$, the mechanisms $\phi$ and $\phi_n$, $n\ge1$, have a common bound $D_K$ on
$[0,K]$. If $h_j\in[0,K]$ and $h_j\to h$ pointwise, then $\phi(h_j)(x)\to\phi(h)(x)$ for every $x$.
\begin{enumerate}[label=\textup{(\roman*)}]
\item If
\[
 \gamma\ge\|b^+\|+2K\|c\|+KA,
\]
then $G(h):=\gamma h-\phi(h)$ and $G_n(h):=\gamma h-\phi_n(h)$ preserve the pointwise order
on $[0,K]$, and $0\le G_n(h)\le G_m(h)\le G(h)$ there for $n\le m$.
\item On the order interval $\{h:\delta\le h\le K\}$, with $\delta>0$, $\phi$ and all
its truncations $\phi_n$ are Lipschitz in the supremum norm with common constant
\begin{equation}\label{eq:positive-lipschitz}
 C_{\delta,K}:=\|b\|+2K\|c\|+\|\eta(\cdot,1)\|
       +KA+A_o+\frac{L}{e\delta}.
\end{equation}
For each fixed $n$, $\phi_n$ is also Lipschitz in the supremum norm on $[0,K]$.
\end{enumerate}
\end{lemma}

\begin{proof}
Write $a=\nu(\{x\})$ and $r=\nu_x(1)$. The bounds following~\eqref{eq:mechanism}
give an integrable majorant $K^2a^2/2+Kr$ on $\{\nu(1)\le1\}$ and the bound one
on $\{\nu(1)>1\}$. Integrating these bounds and using the bounded coefficients gives $D_K$.
Bounded convergence for each finite measure $\nu$, followed by dominated
convergence for $H(x,\dd\nu)$, proves the pointwise continuity assertion.
Kernel integration also proves joint Borel measurability whenever $h$
depends in a Borel fashion on additional parameters.

For $0\le h,k\le K$, write $d=k-h$ and $h_\theta=h+\theta d$, $0\le\theta\le1$.
For $\nu(1)\le1$, the derivative of the integrand along this segment is
\[
 a(1-e^{-\nu(h_\theta)})d(x)-e^{-\nu(h_\theta)}\nu_x(d).
\]
Here $a(1-e^{-\nu(h_\theta)})\le Ka\nu(1)\le K(a^2+r)$. If $d\ge0$, the derivative
is therefore at most $K(a^2+r)d(x)$. The large-offspring integral and $-\eta$ have
nonpositive increments, while the drift and quadratic terms have increment at most
$(\|b^+\|+2K\|c\|)d(x)$. Integrating gives the asserted order preservation.
Since all the maps vanish at zero and the large-mass integrand in $\phi$ is nonpositive,
enlarging the cutoff gives $0\le G_n(h)\le G_m(h)\le G(h)$ for $n\le m$.

For general $d$, the same derivative has absolute value at most
$[Ka^2+(K+1)r]\|d\|$. If $h,k\ge\delta1$ and $\nu(1)>1$, the absolute
derivative of the large-mass integrand is at most
$\nu(1)e^{-\delta\nu(1)}\|d\|\le(e\delta)^{-1}\|d\|$.
Integration gives~\eqref{eq:positive-lipschitz}. At a fixed cutoff $n$, the bound
$n\|d\|$ on $1<\nu(1)\le n$ applies on all of $[0,K]$.
\end{proof}

To compare two solutions we first put them in a common order interval and
then use the kernels $e^{-\gamma t}P_t$ in their mild equations. For the
occupation integral in Section~\ref{subsec:occupation} we also consider the
equation obtained by replacing $-\phi(u_s)$ inside $P_{t-s}$ by
$g_s-\phi(u_s)$, where $g_s(x)=g(s,x)$ is bounded, nonnegative and Borel.
The same convention applies to $\phi_n$.

\begin{lemma}\label{lem:borel-comparison}
Let $u$ be a locally bounded nonnegative Borel solution of the mild equation
\eqref{eq:mild} with initial function $f$ and branching mechanism $\phi$ or one of
its truncations $\phi_n$. Then
\begin{equation}\label{eq:cumulant-bound}
 0\le u_t(x)\le K_t(f):=\|f\|e^{\kappa t}
                +L\int_0^te^{\kappa(t-s)}\dd s,
 \qquad
 \kappa:=\|b^-\|+\|\eta(\cdot,1)\|+A_o.
\end{equation}
Fix $0\le T<\infty$, put $K:=K_T(f)$
and choose $\gamma$ as in Lemma~\ref{lem:mechanism-estimates}\textup{(i)} for this $K$.
If $\inf_E f\ge\varepsilon>0$, then
\begin{equation}\label{eq:cumulant-positive}
 u_t(x)\ge\varepsilon e^{-\gamma t},\qquad x\in E,\quad 0\le t\le T.
\end{equation}
Suppose $f\le h$ and $n\le m$. Let $v$ and $u$ be solutions with initial
functions $f$ and $h$, respectively. If $v$ solves the cutoff equation
for $\phi_n$ and $u$ solves either the cutoff equation for $\phi_m$ or the
full equation, then $v\le u$. If both solve the full equation, the same
comparison holds provided $\inf_E h>0$.
In particular, the full equation has at most one solution from $f\in B(E)^{++}$.

In the presence of a weight $g$, the same bounds hold with $L+\sup g$ in place of $L$
in~\eqref{eq:cumulant-bound} and with $\gamma$ chosen for the resulting $K$.
The comparisons hold whenever the weight in the equation for $v$ is at
most that in the equation for $u$.
\end{lemma}

\begin{proof}
Define a bounded positive operator on Borel functions by
\[
 \mathcal K h(x):=\|b^-\|h(x)+\eta(x,h)
               +\int_{\{\nu(1)\le1\}}\nu_x(h)H(x,\dd\nu).
\]
Its norm is at most $\kappa$. The lower bound $-\nu_x(h)$ for the small-mass integrand
following~\eqref{eq:mechanism} gives $-\phi(h)\le\mathcal K h+L$, also for $\phi_n$.
With a weight this upper bound increases by at most $\sup g$. On $[0,T]$ start from any
constant bound for $u$ and iterate the resulting mild inequality. After $j$ substitutions
the remainder is at most a constant times $(\kappa T)^j/j!$. Summing the exponential
series gives~\eqref{eq:cumulant-bound}.

Apply~\cite[Proposition~2.9]{LiBook} with ordinary time, constant killing rates
$0$ and $\gamma$, and integrand $-\phi(u_s)$. The integrand is Borel and bounded
on each finite time interval by Lemma~\ref{lem:mechanism-estimates}.
Thus~\eqref{eq:mild} is equivalent to
\begin{equation}\label{eq:discounted-mild}
 u_t=e^{-\gamma t}P_tf+
               \int_0^te^{-\gamma(t-s)}P_{t-s}G(u_s)\dd s.
\end{equation}
The same identity holds with $G_n$ in place of $G$. With a weight, $g_s$ is added to
the integrand inside $P_{t-s}$. Choose $\gamma$ as in Lemma~\ref{lem:mechanism-estimates}
for the upper bound on the solution. Since the integral is nonnegative and $P_t1=1$,
the initial term gives~\eqref{eq:cumulant-positive}.

For the comparison, choose a common upper bound $K$ for $v$ and $u$ on $[0,T]$
and a common $\gamma$. Denote by $\Gamma$ the map $G_n$ or $G$ in the equation
for $v$. By part~\textup{(i)} of Lemma~\ref{lem:mechanism-estimates} and the ordering of the weights,
the difference of the two integrands inside $P_{t-s}$ is at most
\[
 \Gamma(v_s\vee u_s)-\Gamma(u_s).
\]
If the mechanism for $v$ is $\phi_n$, let $C_{n,K}$ be a Lipschitz constant
for $\phi_n$ on $[0,K]$. We may then take $C=\gamma+C_{n,K}$ for $\Gamma=G_n$.
When both equations have branching mechanism $\phi$, \eqref{eq:cumulant-positive}
gives $u_s\ge\delta:=(\inf_E h)e^{-\gamma T}>0$ for $0\le s\le T$.
Thus $u_s$ and $v_s\vee u_s$ both lie in $[\delta,K]$, where $\Gamma=G$ has
Lipschitz constant $C=\gamma+C_{\delta,K}$ by~\eqref{eq:positive-lipschitz}.
In either case, starting from $(v_s-u_s)^+\le K1$ and iterating
\eqref{eq:discounted-mild} gives $(v_t-u_t)^+(x)\le K(Ct)^j/j!$ for every
$x\in E$ and $j\ge0$. Letting $j\to\infty$ gives the comparison.
Applying it in both directions gives the asserted uniqueness.
\end{proof}

\subsection{Extremal solutions and the killed Laplace functional}

\begin{proof}[Proof of Theorem~\ref{thm:cumulants}]
By Lemma~\ref{lem:borel-comparison}, $V_t^{(n)}f$ increases with $n$ and is bounded above
by $K_t(f)$. Hence
\begin{equation}\label{eq:minimal-limit}
 \underline V_tf:=\lim_{n\to\infty}V_t^{(n)}f
\end{equation}
is finite, locally bounded and jointly Borel in $(t,x)$.
For every $(s,x)$, the small-mass bound in
Lemma~\ref{lem:mechanism-estimates} and the bound one on the large-mass
integrand imply
\[
 \phi_n(V_s^{(n)}f)(x)\longrightarrow
                    \phi(\underline V_sf)(x).
\]
The uniform bound $D_K$ then permits passage to the limit in the
time and motion integrals. Thus $\underline V f$ solves
\eqref{eq:mild}. By Lemma~\ref{lem:borel-comparison}, every solution from $f$ dominates every
cutoff solution from $f$. Hence $\underline V_\cdot f$ is the least solution. Comparison at each
cutoff also shows that $\underline V_t$ preserves order.

Splitting~\eqref{eq:mild} at $s$ shows that $r\mapsto\underline V_{s+r}f$ solves the equation with
initial function $\underline V_sf$. Minimality gives
$\underline V_{s+t}f\ge\underline V_t(\underline V_sf)$. Conversely, concatenate the least
solution on $[0,s]$ with the least solution started from its value $\underline V_sf$.
By the semigroup property of $P$ and Fubini's theorem, the concatenation solves~\eqref{eq:mild}
with initial function $f$. Its value at $s+t$ therefore dominates $\underline V_{s+t}f$.
This proves the semigroup law for the least solutions.

For $f\ge\varepsilon1$ with $\varepsilon>0$, the solution is unique by
Lemma~\ref{lem:borel-comparison}. For general $f\ge0$, define
\begin{equation}\label{eq:maximal-limit}
 V_tf:=\lim_{j\to\infty}\underline V_t(f+j^{-1}1).
\end{equation}
This is a decreasing limit, uniformly bounded on each finite time
interval. The same dominated-convergence argument shows that it is a
solution of the full equation. If $u$ is any other solution with
initial function $f$, comparison with the positive solution
$\underline V(f+j^{-1}1)$ gives $u\le\underline V(f+j^{-1}1)$.
Letting $j\to\infty$ proves maximality. In particular, the decreasing
limit does not depend on the chosen sequence of positive constants.

For any $\mu\in M(E)$, bounded convergence on the common realization and
monotone convergence under $\mu$ give the first identity in~\eqref{eq:laplace},
\[
 \E_\mu[e^{-S_t(f)}]
 =\lim_n e^{-\mu(V_t^{(n)}f)}=e^{-\mu(\underline V_tf)}.
\]
For $h=f+\varepsilon1$ with $\varepsilon>0$, formula~\eqref{eq:positive-cutoff-transform}
and monotone convergence in~\eqref{eq:minimal-limit} give
\[
 \E_\mu[e^{-X_t(f+\varepsilon1)};\ t<\zeta]
     =\exp\{-\mu(\underline V_t(f+\varepsilon1))\}.
\]
On $\{t<\zeta\}$, the integrand increases to $e^{-X_t(f)}$ as $\varepsilon\downarrow0$.
The cumulants on the right decrease to $V_tf$ by~\eqref{eq:maximal-limit} and are bounded
uniformly for $0<\varepsilon\le1$. Bounded convergence under $\mu$ proves
the second identity in~\eqref{eq:laplace}.

Applying the Markov property of the absorbed process $X$ at time $s$ to
this second identity gives
\[
 e^{-\mu(V_{s+t}f)}
 =\E_\mu\big[e^{-X_s(V_tf)};s<\zeta\big]
 =e^{-\mu(V_s(V_tf))}.
\]
Taking $\mu=\delta_x$ proves $V_{s+t}=V_sV_t$.

At $f=0$, the second identity in~\eqref{eq:laplace} gives
$\Pp_\mu(t<\zeta)=e^{-\mu(e_t)}$. For general $f$, we have $S_t(f)=X_t(f)$
on $\{t<\zeta\}$ by~\eqref{eq:eventual-equality}. Subtracting the two
expectations in~\eqref{eq:laplace} therefore gives
\[
 0\le e^{-\mu(\underline V_tf)}-e^{-\mu(V_tf)}
   =\E_\mu[e^{-S_t(f)};\,\zeta\le t]\le 1-e^{-\mu(e_t)}.
\]
For $\mu=r\delta_x$, divide the inequality by $r$ and let $r\downarrow0$ to obtain
$0\le V_tf(x)-\underline V_tf(x)\le e_t(x)$. For $\mu=\delta_x$, the equality gives
\eqref{eq:fixed-function-gap}. The expectation is positive precisely when
$\Pp_{\delta_x}(\zeta\le t,\,S_t(f)<\infty)>0$.
Since every solution lies between the two extremal solutions, this proves the criterion for $f$.

Finally, by~\eqref{eq:extremal-gap}, $X$ is conservative on finite measures
if and only if $e_t(x)=0$ for all $t,x$. Since the least solution from zero
is zero, this is equivalent to uniqueness at zero. The bound
in~\eqref{eq:extremal-gap} then gives uniqueness for every $f\in B(E)^+$.
The converse follows by taking $f=0$.
\end{proof}

\subsection{Occupation functionals}\label{subsec:occupation}

Fix $0\le T<\infty$, a terminal function $f\in B(E)^+$ and a bounded nonnegative Borel
weight $g$ on $[0,T]\times E$. For a path started at $r\in[0,T]$ the occupation integral is
$\int_0^{T-r}X_s(g_{r+s})\dd s$ on $\{T-r<\zeta\}$. Here $s$ is elapsed time and $r+s$
is the calendar time at which we evaluate $g$. Under the uniform first-moment
bound on large offspring measures, the joint Laplace transform of this integral
and the terminal measure is given by~\cite[Theorem~5.16]{LiBook}. We used this
formula for a single family in~\eqref{eq:generation-laplace}.
For the full process we take the cutoff limit with terminal function $f+\varepsilon1$ at fixed
$\varepsilon>0$. Letting $\varepsilon\downarrow0$ then gives the joint transform on $\{T-r<\zeta\}$.
The corresponding backward equation is
\begin{equation}\label{eq:occupation-equation}
 u_r=P_{T-r}f+\int_r^T P_{s-r}[g_s-\phi(u_s)]\dd s,
 \qquad 0\le r\le T.
\end{equation}

\begin{theorem}\label{thm:occupation}
For each such $T,f,g$, equation~\eqref{eq:occupation-equation} has a least and a greatest
bounded nonnegative Borel solution in the pointwise order. The least
solution is the increasing limit of the cutoff solutions. If $f\ge\varepsilon1$ for some
$\varepsilon>0$, the solution is unique. For general $f$, the unique solutions with terminal
functions $f+\varepsilon1$ decrease pointwise as $\varepsilon\downarrow0$. Their limit is the
greatest solution, whose value at time $r$ we denote by $U_{r,T}^{g}f$.
For $\mu\in M(E)$ and $0\le r\le T$,
\begin{equation}\label{eq:occupation-laplace}
 \E_\mu\left[
 \exp\left\{-X_{T-r}(f)-\int_0^{T-r}X_s(g_{r+s})\dd s\right\};
          T-r<\zeta\right]
 =\exp\{-\mu(U_{r,T}^{g}f)\}.
\end{equation}
\end{theorem}

\begin{proof}
By Lemma~\ref{lem:finite-cutoffs}, we can apply~\cite[Theorem~5.16]{LiBook}
to $X^{(n)}$. Its joint transform from $\mu$ is $\exp\{-\mu(u_r^{(n)})\}$,
where $u^{(n)}$ satisfies~\eqref{eq:occupation-equation} with mechanism $\phi_n$.
Setting $v_t:=u_{T-t}$ in~\eqref{eq:occupation-equation} gives
\[
 v_t=P_t f+\int_0^t P_{t-s}\bigl[g_{T-s}-\phi(v_s)\bigr]\dd s,
 \qquad 0\le t\le T.
\]
Lemma~\ref{lem:borel-comparison} with weight $g_{T-s}$ shows that the cutoff solutions increase
with $n$ and have a common upper bound. The dominated-convergence arguments
in~\eqref{eq:minimal-limit} and~\eqref{eq:maximal-limit} apply to the reversed equation.
Comparison identifies $\lim_n u^{(n)}$ as the least solution and gives uniqueness when
$\inf_E f>0$. For general $f$, every solution is bounded above by each solution with
terminal function $f+\varepsilon1$, so their decreasing limit is the greatest solution.

Fix $r$ and first suppose $f\ge\varepsilon1$ for some $\varepsilon>0$. On
$\{T-r<\zeta\}$, Theorem~\ref{thm:realization}\textup{(iii)} gives agreement of all
sufficiently large cutoff paths with $X$ throughout $[0,T-r]$. Their occupation integrals therefore agree
exactly, even though $g$ is only Borel. These integrals are finite,
since the total-mass path is bounded on this compact interval.
On $\{T-r\ge\zeta\}$, the terminal factor is at most $\exp\{-\varepsilon X_{T-r}^{(n)}(1)\}$
and tends to zero by Proposition~\ref{prop:explosion}. Bounded convergence
gives~\eqref{eq:occupation-laplace} for $f\in B(E)^{++}$. Replacing $f$ by
$f+\varepsilon1$ and letting $\varepsilon\downarrow0$ proves the formula
for every $f\in B(E)^+$. Taking $g=0$ recovers the second identity
in~\eqref{eq:laplace} at time $T-r$.
\end{proof}

\subsection{Uniform estimates and laws of killed paths}

Let $h_n(x):=H(x,\{\nu:\nu(1)>n\})$ be the rate of births of mass greater
than $n$ per unit of population mass at $x$, and set $\rho_n:=\sup_{x\in E}h_n(x)$.
For each fixed $x$, $h_n(x)\downarrow0$ by~\eqref{eq:large-bound}, since
every offspring measure is finite.
The next two propositions give bounds in terms of $\rho_n$ for the cumulants
and for paths killed at a fixed mass level. On bounded time intervals the
laws of these paths converge in total variation for each initial measure.
Convergence is uniform over initial measures under the additional condition
\begin{equation}\label{eq:uniform-tail}
 \rho_n\longrightarrow0\qquad(n\to\infty).
\end{equation}
The first-moment bound on large offspring measures in~\cite[(2.28)]{LiBook}
implies~\eqref{eq:uniform-tail}, since
\[
 \rho_n\le\frac1n\sup_{x\in E}
              \int_{\{\nu(1)>1\}}\nu(1)H(x,\dd\nu).
\]
Example~\ref{ex:lifetime-atom} shows that the converse fails.

\begin{proposition}\label{prop:uniform-cumulants}
For $T<\infty$ and $0<\varepsilon\le M<\infty$, there is $C<\infty$, independent of $n$, such that, for $\varepsilon1\le f,h\le M1$ and $0\le t\le T$,
\begin{equation}\label{eq:uniform-cumulant-error}
 \|V_t^{(n)}f-V_th\|
 \le e^{Ct}\|f-h\|+\rho_n\int_0^te^{C(t-s)}\dd s.
\end{equation}
For the backward equations with a common bounded nonnegative occupation weight, the cutoff
solution with terminal function $f$ and the full solution with terminal function $h$ satisfy
the same estimate, with $T-r$ in place of $t$ and $C$ also depending on a bound for the weight.
Under~\eqref{eq:uniform-tail}, taking $h=f$ gives convergence in the supremum norm, uniformly
over the indicated times and functions $f$.
\end{proposition}

\begin{proof}
By~\eqref{eq:cumulant-bound}, $K:=K_T(M1)$ bounds both the cutoff solution $V^{(n)}f$ and
the full solution $Vh$ on $[0,T]$. Choose $\gamma$ for this $K$ as in
Lemma~\ref{lem:mechanism-estimates}, and put
$\delta=\varepsilon e^{-\gamma T}$. By
\eqref{eq:cumulant-positive}, all solutions lie in $[\delta,K]$.
Furthermore, for every nonnegative bounded $v$,
\[
 |\phi(v)(x)-\phi_n(v)(x)|
  \le h_n(x)\le\rho_n.
\]
Subtract the two mild equations. If $|V_s^{(n)}f-V_sh|\le a(s)1$ for $0\le s\le t$, the preceding
bound and~\eqref{eq:positive-lipschitz} bound the difference at time $t$ by
$\|f-h\|+\int_0^t[C_{\delta,K}a(s)+\rho_n]\dd s$. Iterating from $a\equiv2K$ as in
the proof of Lemma~\ref{lem:borel-comparison} gives~\eqref{eq:uniform-cumulant-error}
with $C=C_{\delta,K}$. For the backward equation, reverse time as in
Theorem~\ref{thm:occupation}. The common occupation weight cancels on subtraction
and enters the constants only through the upper bound for the solutions.
\end{proof}

The cutoff $n$ bounds the mass of an individual offspring measure.
We now compare paths up to a level $R>0$ of total population mass.
For a path $W$ with lifetime, give $W_t(1)$ the value infinity at and
after its lifetime and set
\[
 \tau_R(W):=\inf\{t\ge0:W_t(1)\ge R\},\qquad
 W_t^{[R]}:=
 \begin{cases}W_t,&t<\tau_R(W),\\\Delta,&t\ge\tau_R(W).\end{cases}
\]
Here and in the next proposition $\Delta$ may be taken isolated.
We consider laws on the space of paths with the coordinate
$\sigma$-field, and use the convention
$d_{\mathrm{TV}}(\alpha,\gamma):=\sup_B|\alpha(B)-\gamma(B)|$.
Write $\mathcal L_\mu$ for the law under $\Pp_\mu$ and $W_{[0,T]}$
for the restriction of a path $W$ to $[0,T]$.

\begin{proposition}\label{prop:stopped-paths}
For every finite initial measure $\mu$ and finite $R,T>0$, the common
realization satisfies
\begin{equation}\label{eq:stopped-eventual}
 (X^{(n)})^{[R]}=X^{[R]}\text{ on }[0,T]
 \quad\text{for all sufficiently large }n,\quad\Pp_\mu\text{-a.s.}
\end{equation}
Consequently the laws of these two paths on $[0,T]$ converge in
total variation. For every $n\ge1$,
\begin{multline}\label{eq:stopped-tv}
 d_{\mathrm{TV}}\big(\mathcal L_\mu((X^{(n)})^{[R]}_{[0,T]}),
                 \mathcal L_\mu(X^{[R]}_{[0,T]})\big)\\
 \le \Pp_\mu\big((X^{(n)})^{[R]}\ne X^{[R]}\text{ on }[0,T]\big)
 \le 1-e^{-RT\rho_n}.
\end{multline}
For fixed $R,T$, the probability of disagreement tends to zero uniformly over
$\mu\in M(E)$ under~\eqref{eq:uniform-tail}.
\end{proposition}

\begin{proof}
The paths are adapted and right continuous, so both entrance times are
stopping times in the usual augmented filtration by the debut theorem.
If $\mu(1)\ge R$, both paths are killed at time zero.
Otherwise $T\wedge\tau_R(X)<\zeta$ almost surely by
Theorem~\ref{thm:realization}\textup{(ii)}. By part~\textup{(iii)}, for all
sufficiently large $n$ the paths agree up to and including this time, so
their killed paths agree on $[0,T]$. This proves~\eqref{eq:stopped-eventual}.

Let $D_n$ be the event that the killed paths differ on $[0,T]$. It is
measurable since we need only compare the paths at rational times and at
$T$. The coupling inequality gives the first inequality in~\eqref{eq:stopped-tv},
and $\Pp_\mu(D_n)\to0$ by bounded convergence.

To compute $\Pp_\mu(D_n)$, we condition on the tree retained at cutoff
$n$. Given a family path, its Poisson marks with $1<\nu(1)\le n$ and those
with $\nu(1)>n$ are independent. Construct the retained tree using only
the former marks, numbering the retained children of each parent in order
of birth so that the labels reveal no omitted marks. Let $\mathcal R_n$
be the completed $\sigma$-field generated by the retained tree, its family
paths and its retained marks. The time $\theta_n:=T\wedge\tau_R(X^{(n)})$
is then $\mathcal R_n$-measurable.

Conditional on $\mathcal R_n$, the omitted marks of the retained families
are independent Poisson random measures with intensities given
by~\eqref{eq:family-birth-intensity} on $\{\nu(1)>n\}$. Indeed, at each
generation the retained children and their paths are sampled independently
of these marks given the parent paths. Merging the two lists of marks for
each parent in order of age and starting independent subtrees at the omitted
marks recovers the construction of Section~\ref{subsec:families}.

The first omitted birth must have a retained parent and, by
Lemma~\ref{lem:first-omitted-birth}, precedes any finite explosion.
By~\eqref{eq:finite-family-count} only finitely many retained families
are born by $T$ almost surely. Superposing their omitted marks in calendar
time gives, conditionally on $\mathcal R_n$, a Poisson process on $[0,T]$
with intensity $X_s^{(n)}(h_n)\dd s$. Its first point, if present, occurs
at $\kappa_n$. Hence
\begin{equation}\label{eq:conditional-omission}
 \Pp_\mu(\kappa_n>\theta_n\mid\mathcal R_n)
 =\exp\left\{-\int_0^{\theta_n}X_s^{(n)}(h_n)\dd s\right\}.
\end{equation}
The conditional intensity is diffuse, so $\Pp_\mu(\kappa_n=\theta_n)=0$.
If $\kappa_n>\theta_n$, the paths agree through $\theta_n$
by~\eqref{eq:first-omitted-mark} and their killed paths agree on $[0,T]$.
If $\kappa_n<\theta_n$, the truncation is still below $R$ at $\kappa_n$.
The full process has the additional offspring measure, so the killed paths
differ at $\kappa_n$ even if this birth causes the full process to reach
or exceed $R$. Thus~\eqref{eq:conditional-omission} gives
\begin{equation}\label{eq:disagreement-probability}
 \Pp_\mu(D_n)
 =\E_\mu\left[1-\exp\left\{-\int_0^{\theta_n}X_s^{(n)}(h_n)\dd s\right\}\right]
 \le 1-e^{-RT\rho_n},
\end{equation}
since $X_s^{(n)}(1)<R$ for $s<\theta_n$ and $h_n\le\rho_n$.
This proves~\eqref{eq:stopped-tv} and the asserted uniform convergence.
\end{proof}

\begin{remark*}
By~\eqref{eq:extremal-limits}, suppressing births of mass greater
than $n$ gives cumulants increasing to $\underline V_tf$. Killing
the process at the first such birth gives cumulants decreasing to
$V_tf$. Indeed, for $\mu\in M(E)$, $f\in B(E)^+$ and $t\ge0$,
\[
 \E_\mu\!\left[\exp\left\{-X_t^{(n)}(f)
       -\int_0^t X_s^{(n)}(h_n)\dd s\right\}\right]
 =\E_\mu[e^{-X_t(f)};\ t<\kappa_n]
 \ \uparrow\ e^{-\mu(V_tf)}.
\]
For the equality, condition on the retained tree as in the proof of
Proposition~\ref{prop:stopped-paths}, now using the deterministic
time $t$ in place of $\theta_n$. On $\{t<\kappa_n\}$ the two processes
agree up to time $t$ by Lemma~\ref{lem:first-omitted-birth}.
Only finitely many marked births occur by $t$ on $\{t<\zeta\}$,
whereas $\kappa_n<\zeta$ for every $n$ on $\{\zeta<\infty\}$.
Thus $\{t<\kappa_n\}\uparrow\{t<\zeta\}$, and the limit follows
from~\eqref{eq:laplace}. By~\cite[Corollary~5.17]{LiBook} applied
with mechanism $\phi_n$ and occupation weight $h_n$, the negative
logarithm of the left-hand side is linear in $\mu$. Taking
$\mu=\delta_x$ gives the asserted decrease of the cumulants.
Taking $f=0$ gives an approximation to $\Pp_\mu(t<\zeta)$ from below.
\end{remark*}

\section{Total mass and the distribution of the lifetime}\label{sec:lifetime}

Let $X$ start from $\mu\in M(E)$. By Theorem~\ref{thm:realization}\textup{(ii)},
its lifetime $\zeta$ is positive almost surely. Recall from~\eqref{eq:extremal-gap}
that $\Pp_\mu(t<\zeta)=e^{-\mu(e_t)}$, where $e_t=V_t0$. Taking $\mu=\delta_x$
shows that $e_t(x)$ is nondecreasing in $t$. Monotone convergence under any
finite $\mu$ now gives
\begin{equation}\label{eq:lifetime-infinite}
 \Pp_\mu(\zeta=\infty)=e^{-\mu(e_\infty)},\qquad
 e_\infty(x):=\lim_{t\to\infty}e_t(x)\in[0,\infty].
\end{equation}
In particular, from the zero measure the lifetime is infinite almost surely.

We first use continuous-state branching processes (CSBPs) to
compute or bound $e_t$. We then examine how spatial motion affects
the regularity of the lifetime distribution.

\subsection{Total mass and comparison of lifetimes}

Suppose that there is a function $\Psi:[0,\infty)\to\R$ such that
\begin{equation}\label{eq:homogeneous-mechanism}
 \phi(x,q1)=\Psi(q),\qquad x\in E,\ q\ge0.
\end{equation}
Only the values of $\phi$ on constant functions must be independent of position. The offspring
measures may distribute their mass differently at different locations, and the motion may be any
conservative Borel right process. We give $X_t(1)$ the value $\infty$ for $t\ge\zeta$.

\begin{proposition}\label{prop:total-mass}
Under~\eqref{eq:homogeneous-mechanism}, $(X_t(1))_{t\ge0}$ is the continuous-state branching
process with mechanism $\Psi$, absorbed at infinity upon explosion. For $q>0$ we have
$V_t(q1)=v_t(q)1$, where $v_\cdot(q)$ is the unique positive solution of
\begin{equation}\label{eq:csbp-ode}
 \frac{\dd}{\dd t}v_t(q)=-\Psi(v_t(q)),\qquad v_0(q)=q.
\end{equation}

From any finite initial measure of positive mass, explosion has positive probability if and only if there exists $a>0$ such that
\begin{equation}\label{eq:csbp-explosion-criterion}
 \Psi(q)<0\quad(0<q<a),\qquad
 \int_0^a\frac{\dd q}{-\Psi(q)}<\infty.
\end{equation}
When \eqref{eq:csbp-explosion-criterion} holds, let
$q_*:=\sup\{q>0:\Psi(q)<0\}\in(0,\infty]$. The function $e(t)$
defined by
\begin{equation}\label{eq:csbp-lifetime-inverse}
 \int_0^{e(t)}\frac{\dd q}{-\Psi(q)}=t,
 \qquad 0<e(t)<q_*,\quad t>0,
\end{equation}
satisfies $V_t0=e(t)1$. For $z:=\mu(1)>0$,
\begin{align}
 \Pp_\mu(t<\zeta)&=e^{-ze(t)},\label{eq:csbp-survival}\\
 \Pp_\mu(\zeta\in\dd t)
    &=z[-\Psi(e(t))]e^{-ze(t)}\dd t,\qquad t>0,
       \label{eq:csbp-density}\\
 \Pp_\mu(\zeta=\infty)&=e^{-zq_*}.\label{eq:csbp-infinite}
\end{align}
In the explosive case, the nonnegative solutions of $u'=-\Psi(u)$ with $u(0)=0$ are zero and
the functions $t\mapsto e((t-a)^+)$ for $a\ge0$, with $e(0):=0$.
In the conservative case, $V_t0=0$ and $\zeta=\infty$ almost surely.
\end{proposition}

\begin{proof}
Fix $x_0\in E$ and push $H(x_0,\dd\nu)$ forward under
$\nu\mapsto\nu(1)$ to obtain a measure $m$ on $(0,\infty)$. Then
\[
 \Psi(q)=\alpha q+c(x_0)q^2+
  \int_0^\infty(e^{-qr}-1+qr\one_{\{r\le1\}})m(\dd r),
\]
where
\[
 \alpha=b(x_0)-\eta(x_0,1)
            -\int_{\{\nu(1)\le1\}}\nu_{x_0}(1)H(x_0,\dd\nu).
\]
The coefficient $\alpha$ is finite, and
$\int(1\wedge r^2)m(\dd r)\le2A+L$. Thus $\Psi$ is a CSBP
branching mechanism with $\Psi(0)=0$. For $q>0$ its cumulant $v_t(q)$ is the unique
strictly positive solution of~\eqref{eq:csbp-ode} on $[0,\infty)$
\cite[pp.~95--96]{LiBook}. Since $P_t1=1$, the function $v_t(q)1$ solves~\eqref{eq:mild}
from $q1$, and uniqueness in Theorem~\ref{thm:cumulants}\textup{(i)} gives $V_t(q1)=v_t(q)1$.

Let $\mathcal F_s^X$ be the usual natural filtration of $X$ at time $s$.
The Markov property and the second identity in~\eqref{eq:laplace} give, for $q>0$,
\[
 \E_\mu[e^{-qX_{s+t}(1)}\mid\mathcal F_s^X]
       =\exp\{-X_s(1)v_t(q)\},
\]
where both sides vanish on $\{s\ge\zeta\}$. These transforms determine the conditional
law on $[0,\infty)$, and their limit as $q\downarrow0$ gives its total mass there.
Thus the conditional law on $[0,\infty]$ is the CSBP transition law from $X_s(1)$,
with infinity absorbing. The total mass has right-continuous paths with left limits
by Theorem~\ref{thm:realization}.

The Ogura--Grey criterion now gives~\eqref{eq:csbp-explosion-criterion} for explosion
from positive initial mass~\cite[p.~1593 and Corollary~5(2)]{CPU13}. The equivalent
criterion for conservativeness is given in~\cite[(3.75)]{LiBook}.
By~\eqref{eq:extremal-limits}, $V_t0=e(t)1$ with $e(t):=\lim_{q\downarrow0}v_t(q)$.
In the conservative case $e(t)=0$ by~\eqref{eq:extremal-gap}. In the explosive case
convexity gives $\Psi<0$ on $(0,q_*)$. Put $F(r):=\int_0^r[-\Psi(q)]^{-1}\dd q$ for
$0\le r<q_*$. Then $F(r)\uparrow\infty$ as $r\uparrow q_*$, by local Lipschitz
continuity of $\Psi$ at its zero when $q_*<\infty$, and by $-\Psi(q)\le\kappa q+L$
when $q_*=\infty$, as in the proof of Lemma~\ref{lem:borel-comparison}.
Separation of variables from $0<q<q_*$ gives $F(v_t(q))=F(q)+t$.
Letting $q\downarrow0$ yields $e(t)=F^{-1}(t)$ and~\eqref{eq:csbp-lifetime-inverse}.

For any nonzero nonnegative solution $u$ from zero, let $a:=\inf\{t:u(t)>0\}$.
Once positive, $u$ increases and stays in $(0,q_*)$ at finite times. Hence
$(F\circ u)'=1$ on $(a,\infty)$, which gives $u(t)=e(t-a)$ for $t>a$.
Conversely, joining $e(t-a)$ to zero at $a$ gives a solution since $e'(0+)=-\Psi(0)=0$.
Formula~\eqref{eq:csbp-survival} follows from~\eqref{eq:extremal-gap}.
Differentiation gives~\eqref{eq:csbp-density}. Since $e(t)\uparrow q_*$,
\eqref{eq:lifetime-infinite} gives~\eqref{eq:csbp-infinite}.
\end{proof}

When $\phi(x,q1)$ depends on $x$, we can still bound
$\Pp_\mu(t<\zeta)$ by comparison with two CSBPs. For multitype processes,
Chaumont and Lamoureux~\cite[Lemma~4.2]{ChaumontLamoureux2026} used
strict bounds on the mechanisms to compare solutions of the backward
equations with scalar solutions. Here we allow a general conservative
Borel right motion and non-strict bounds on $\phi(x,q1)$, uniform in $x$.

\begin{proposition}[Comparison of lifetimes]\label{prop:lifetime-comparison}
Let $\Psi_-$ and $\Psi_+$ be branching mechanisms of CSBPs with
$\Psi_\pm(0)=0$ such that
\[
 \Psi_-(q)\le\phi(x,q1)\le\Psi_+(q),\qquad x\in E,\quad q\ge0.
\]
For $q>0$ let $v_\pm(t,q)$ solve~\eqref{eq:csbp-ode} with $\Psi_\pm$ in
place of $\Psi$, and put $e_\pm(t):=\lim_{q\downarrow0}v_\pm(t,q)$.
For $t\ge0$, $x\in E$ and $\mu\in M(E)$ with $z=\mu(1)$,
\begin{equation}\label{eq:lifetime-comparison}
 e_+(t)\le e_t(x)\le e_-(t),\qquad
 e^{-ze_-(t)}\le\Pp_\mu(t<\zeta)\le e^{-ze_+(t)}.
\end{equation}
If the CSBP with mechanism $\Psi_-$ is conservative, then $X$ is
conservative on finite measures and~\eqref{eq:mild} has a unique
solution for every $f\in B(E)^+$. If the CSBP with mechanism $\Psi_+$
has positive probability of explosion from positive mass, then
$\Pp_\mu(\zeta<t)>0$ for every $t>0$ and $z>0$. If that CSBP explodes
almost surely from positive mass, so does $X$ for $z>0$.
\end{proposition}

\begin{proof}
Fix $q,T>0$. Put $u_t=V_t(q1)$ and $w_t^\pm=v_\pm(t,q)1$.
By~\eqref{eq:cumulant-bound}--\eqref{eq:cumulant-positive} and the
strict positivity and continuity of $v_\pm(\cdot,q)$, all three functions
take values in some $[\delta,K]$ with $\delta>0$ for $0\le t\le T$.
By Lemma~\ref{lem:mechanism-estimates}\textup{(i)--(ii)}, we may choose
$\gamma\ge0$ so that $G(h)=\gamma h-\phi(h)$ preserves order and is
Lipschitz on this interval. The bounds on $\phi$ give
\[
 \partial_s w_s^++\gamma w_s^+\le G(w_s^+),\qquad
 \partial_s w_s^-+\gamma w_s^-\ge G(w_s^-).
\]
Apply $e^{-\gamma(t-s)}P_{t-s}$ and integrate over $0\le s\le t$.
Since $P_r1=1$, $w^+$ and $w^-$ are respectively a subsolution and a
supersolution of~\eqref{eq:discounted-mild} from $q1$. For
$(h,k)=(w^+,u)$ or $(u,w^-)$, we have
$G(h_s)-G(k_s)\le G(h_s\vee k_s)-G(k_s)$. As in the proof of
Lemma~\ref{lem:borel-comparison}, iteration gives
$(h_t-k_t)^+\le K(Ct)^j/j!$ for every $j\ge0$, where $C$ is a Lipschitz
constant of $G$ on $[\delta,K]$. Thus
\[
 v_+(t,q)\le V_t(q1)(x)\le v_-(t,q).
\]
By uniqueness for $q>0$ and~\eqref{eq:extremal-limits},
$V_t(q1)=\underline V_t(q1)\downarrow V_t0$ as $q\downarrow0$.
Now~\eqref{eq:extremal-gap} gives~\eqref{eq:lifetime-comparison}.

By Proposition~\ref{prop:total-mass} on a one-point space, the two
CSBPs have survival probabilities $e^{-ze_\pm(t)}$ from mass $z$.
If the CSBP with mechanism $\Psi_-$ is conservative, then $e_-\equiv0$,
so $e_t=0$ and Theorem~\ref{thm:cumulants}\textup{(iii)} applies.
If the CSBP with mechanism $\Psi_+$ is explosive, then $e_+(t/2)>0$
for $t>0$ by~\eqref{eq:csbp-lifetime-inverse}. Hence
$\Pp_\mu(\zeta<t)\ge1-e^{-ze_+(t/2)}>0$ for $z>0$.
If it explodes almost surely from positive mass, the upper bound
in~\eqref{eq:lifetime-comparison} tends to zero as $t\to\infty$ for $z>0$.
\end{proof}

\begin{corollary}[Spatially varying stable branching]\label{cor:stable-lifetime}
Suppose $\phi(x,q1)=-a(x)q^\beta$ for $x\in E$ and $q\ge0$, where
$0<\beta<1$ and $0<a_*\le a(x)\le a^*<\infty$. Put $p=1/(1-\beta)$.
For $\mu\in M(E)$ with $z=\mu(1)>0$ and $t\ge0$,
\begin{equation}\label{eq:stable-lifetime}
 1-\exp\{-z[(1-\beta)a_*t]^p\}
 \le\Pp_\mu(\zeta\le t)\le
 1-\exp\{-z[(1-\beta)a^*t]^p\}.
\end{equation}
In particular, $\Pp_\mu(\zeta\le t)\asymp t^p$ as $t\downarrow0$ and
$\Pp_\mu(\zeta<\infty)=1$.
\end{corollary}

\begin{proof}
For $a>0$, $-aq^\beta$ is a CSBP branching mechanism since integration
by parts gives
\[
 q^\beta=c_\beta\int_0^\infty(1-e^{-qr})r^{-1-\beta}\dd r,
 \qquad c_\beta=\frac{\beta}{\Gamma(1-\beta)}.
\]
The solution of $v'=av^\beta$ from $q>0$ is
$[q^{1-\beta}+(1-\beta)at]^p$. Take $\Psi_-(q)=-a^*q^\beta$ and
$\Psi_+(q)=-a_*q^\beta$ in~\eqref{eq:lifetime-comparison} and pass to
complements. The remaining assertions follow by letting $t$ tend to
zero and infinity, respectively.
\end{proof}

\begin{example}[Sharpness of the small-time bounds]\label{ex:stable-sharpness}
Fix $0<\beta<1$ and use $p$ and $c_\beta$ as in
Corollary~\ref{cor:stable-lifetime} and its proof. For $0<a_*<a^*<\infty$,
both bounds in~\eqref{eq:stable-lifetime} can be asymptotically sharp
in the same model. On $E=[0,1]\times\{0,1\}$
take the continuous deterministic motion $(x,i)\mapsto(y_t(x),i)$,
where $y_t(x)=(x+t)\wedge1$. Let $b=c=\eta=0$ and put
\[
 H((x,i),\dd\nu)=a(x)c_\beta\int_0^\infty
       \delta_{r\delta_{(x,1-i)}}(\dd\nu)\,r^{-1-\beta}\dd r
\]
for a Borel function $a:[0,1]\to[a_*,a^*]$. All offspring are placed
away from the parent, so the compensation term vanishes. We have
$A\le a^*c_\beta/(1-\beta)$, $L\le a^*c_\beta/\beta$ and
$\phi((x,i),f)=-a(x)f(x,1-i)^\beta$.

For $q>0$ let
\[
 U_t(x,i)=\left[q^{1-\beta}+(1-\beta)
                    \int_0^t a(y_r(x))\dd r\right]^p.
\]
This function is jointly Borel and bounded on each $[0,T]\times E$.
To verify~\eqref{eq:mild}, fix $t$ and $x$. By the flow property,
$F(s):=U_s(y_{t-s}(x),1-i)$ is given by the same expression with the
integral over $[t-s,t]$. Thus $F$ is absolutely continuous,
$F(0)=q$ and $F'(s)=a(y_{t-s}(x))F(s)^\beta$ almost everywhere.
Since $U_t$ is independent of $i$, integration gives~\eqref{eq:mild}
from $q1$. By uniqueness $U_t=V_t(q1)$. Letting $q\downarrow0$ gives,
for $\mu=z\delta_{(0,0)}$ with $z>0$ and $0\le t\le1$,
\[
 \Pp_\mu(\zeta\le t)=1-\exp\left\{-z
           \left[(1-\beta)\int_0^t a(r)\dd r\right]^p\right\}.
\]
Put $r_n=2^{-2^n}$ for $n\ge1$. On $(r_{n+1},r_n]$ set $a=a_n$,
where $a_n=a_*$ for even $n$ and $a_n=a^*$ for odd $n$, and put
$a=a_*$ elsewhere. Since $r_{n+1}=r_n^2$,
\[
 \left|r_n^{-1}\int_0^{r_n}a(r)\dd r-a_n\right|
 \le(a^*-a_*)r_n\longrightarrow0.
\]
Since $1-e^{-u}\sim u$ as $u\downarrow0$, the lower and upper bounds
in~\eqref{eq:stable-lifetime} are attained to first order along the
even and odd subsequences, respectively. Thus
\[
 \liminf_{t\downarrow0}\frac{\Pp_\mu(\zeta\le t)}{t^p}
     =z[(1-\beta)a_*]^p,\qquad
 \limsup_{t\downarrow0}\frac{\Pp_\mu(\zeta\le t)}{t^p}
     =z[(1-\beta)a^*]^p.
\]
\end{example}

\subsection{No spatial motion}

We now take $P_t=I$, the identity on $B(E)$, and allow $\phi(x,q1)$ to depend
on $x$ for fixed $q>0$. Through non-local branching, $\phi(x,V_sf)$
in~\eqref{eq:mild} can involve values of $V_sf$ at other sites. To differentiate
$t\mapsto\Pp_\mu(t<\zeta)$ for a finite initial measure $\mu$, we first
differentiate $e_t(x)$ for each $x$ and bound its derivative uniformly in $x$.

\begin{theorem}\label{thm:no-motion}
Suppose $P_t=I$. For every $f\in B(E)^+$, the map $t\mapsto V_tf$ is
locally Lipschitz in the supremum norm. For every $x\in E$, the real-valued function $t\mapsto V_tf(x)$
is continuously differentiable, with
\begin{equation}\label{eq:pointwise-ode}
 \partial_tV_tf(x)=-\phi(x,V_tf),\qquad t\ge0,
\end{equation}
where the derivative at zero is a right derivative. For every $\mu\in M(E)$, the lifetime law
on $(0,\infty)$ has the continuous density
\begin{equation}\label{eq:no-motion-density}
 \Pp_\mu(\zeta\in\dd t)
       =e^{-\mu(e_t)}\mu(\partial_te_t)\dd t,\qquad t>0.
\end{equation}
This density extends continuously to zero with value zero.
If $f\in B(E)^{++}$, then $t\mapsto V_tf$ belongs to
$C^1([0,T],B(E))$ for every finite $T$, without an additional tail
condition. Under \eqref{eq:uniform-tail}, this norm $C^1$ conclusion
holds for every $f\in B(E)^+$.
\end{theorem}

\begin{proof}
In the absence of motion the mild equation becomes
\begin{equation}\label{eq:no-motion-integral}
 V_tf(x)=f(x)-\int_0^t\phi(x,V_sf)\dd s.
\end{equation}
Fix $T<\infty$ and let $K$ bound $V_sf$ for $0\le s\le T$.
Lemma~\ref{lem:mechanism-estimates} bounds the absolute value of the
integrand by $D_K$, uniformly in $s,x$. Subtracting
\eqref{eq:no-motion-integral} at two times gives
$\|V_tf-V_sf\|\le D_K|t-s|$. In particular, $V_sf(y)$ is continuous
in $s$ for every $y$. The pointwise continuity assertion in
Lemma~\ref{lem:mechanism-estimates}, applied with $x$ fixed, now makes
$s\mapsto\phi(x,V_sf)$ continuous. Ordinary one-dimensional
integration proves \eqref{eq:pointwise-ode} and continuity of this
derivative. Its absolute value remains bounded by $D_K$ uniformly in
$x$ and $s\le T$.

Since $e_t(x)$ is nondecreasing in $t$, its derivative is nonnegative. The uniform bound
on the derivative permits differentiation under each finite measure $\mu$ and gives continuity
of $t\mapsto\mu(\partial_t e_t)$ by dominated convergence. Differentiating $1-e^{-\mu(e_t)}$
gives~\eqref{eq:no-motion-density}. At zero, $\partial_t e_t(x)|_{t=0+}=-\phi(x,0)=0$,
so the continuous extension of the density takes the value zero there.

For differentiability in the supremum norm we also need norm continuity of $t\mapsto\phi(V_tf)$.
When $f\in B(E)^{++}$ this follows from the positive lower bound
\eqref{eq:cumulant-positive} and the Lipschitz estimate~\eqref{eq:positive-lipschitz}.
For general $f\ge0$, assume~\eqref{eq:uniform-tail}. For $0\le h,k\le K$, the
finite-cutoff Lipschitz estimate gives
\[
 \|\phi(h)-\phi(k)\|
          \le C_{n,K}\|h-k\|+2\rho_n.
\]
First choosing $n$ large and then $\|h-k\|$ small gives uniform norm continuity of $\phi$
on $[0,K]$. In either case $s\mapsto\phi(V_sf)$ is norm continuous. Its integral in
$B(E)$, evaluated at $x$, is the integral in~\eqref{eq:no-motion-integral}.
The fundamental theorem of calculus in $B(E)$ now gives the asserted norm derivative.
\end{proof}

\begin{example}\label{ex:no-uniform-tail}
Without the uniform tail condition~\eqref{eq:uniform-tail}, the total variation
convergence in Proposition~\ref{prop:stopped-paths} need not be uniform over initial
measures. The cutoff cumulants in Proposition~\ref{prop:uniform-cumulants} can
also fail to converge uniformly in space even for a constant function $q1$
with $q>0$. Take $E=\N$ with the discrete topology and no spatial motion, and put
\[
 b=c=\eta=0,\qquad M_j:=2^j,\qquad
 H(j,\dd\nu)=\delta_{M_j\delta_j}(\dd\nu).
\]
Here $\delta_j$ is unit mass at site $j$, and $\delta_{M_j\delta_j}$
is the unit point mass on $M(E)^\circ$ at the offspring measure
$M_j\delta_j$. Then $A=0$, $L=1$, and $\rho_n=1$ for every $n$.
All offspring at site $j$ remain there. For each $n$ choose $j$ with
$M_j>n$ and start both processes from $\delta_j$. The truncation is constant,
while the first birth in the full process takes its mass above $2$.
At level $R=2$ we have $\theta_n=T$ and $X_s^{(n)}(h_n)=1$ in
\eqref{eq:disagreement-probability}, so the killed paths differ on $[0,T]$
with probability $1-e^{-T}$. This is also their total variation distance,
since the probability that the killed path is at $\Delta$ at time $T$
is $1-e^{-T}$ for the full process and zero for the truncation.

At each site $j$, the full equation for $u(t):=V_tf(j)$ reads $u'=1-e^{-M_ju}$ with
$u(0)=f(j)$. Since $w=e^{M_ju}-1$ solves $w'=M_jw$, every solution has the same coordinate value
\[
 V_tf(j)=M_j^{-1}\log\!\left(1+(e^{M_j f(j)}-1)e^{M_jt}\right).
\]
For $f=q1$ with $q>0$, this value tends to $q+t$ as $j\to\infty$, while $V_t^{(n)}(q1)(j)=q$
whenever $M_j>n$. Thus $\|V_t(q1)-V_t^{(n)}(q1)\|\ge t$ for every $n$ and $t>0$.

Pointwise differentiability need not imply differentiability in the supremum
norm. For a prescribed $t_*>0$, take $f(j):=M_j^{-1}\log(1+e^{-M_jt_*})$.
Then $f$ is strictly positive with $\inf_E f=0$, and
\begin{equation}\label{eq:norm-counterexample}
 V_tf(j)=M_j^{-1}\log(1+e^{M_j(t-t_*)}).
\end{equation}
Its pointwise derivative at $t_*$ is $1/2$ at every coordinate.
If a norm right derivative existed, continuity of coordinate
evaluation would force it to be $\tfrac12 1$. But for every $h>0$,
\[
 \lim_{j\to\infty}
 \frac{V_{t_*+h}f(j)-V_{t_*}f(j)}{h}=1.
\]
The right difference quotient thus stays at norm distance at least
$1/2$ from the only possible derivative. The trajectory has no norm
right derivative at $t_*$. It still has norm Lipschitz constant one
and is pointwise $C^1$, as Theorem~\ref{thm:no-motion} asserts.
\end{example}

\begin{example}\label{ex:infinite-mean-no-tail}
We next give an example in which the first moment of the offspring kernel is
infinite at every site and explosion occurs almost surely from $\delta_1$.
On $E=\N$ with no spatial motion, take $b=c=\eta=0$ and
\[
 H(k,\dd\nu)=\delta_{2^{k+1}\delta_{k+1}}(\dd\nu)
       +\sum_{j\ge1}2^{-j}
                  \delta_{2^{k+j+1}\delta_{k+1}}(\dd\nu).
\]
Then $A=0$, $L=2$, and $\rho_n\ge1$ for every $n$. Moreover,
\[
 \int\nu(1)H(k,\dd\nu)
 \ge\sum_{j\ge1}2^{-j}2^{k+j+1}=\infty.
\]
Here $\phi_1=0$ and there is no motion, so each family retains its initial measure.
In the tree of Section~\ref{subsec:families}, start with the root of mass one at site $1$.
Whenever the chosen family is at site $k$, follow the first of its children born
with measure $2^{k+1}\delta_{k+1}$. By the first term of the kernel, such births
occur at rate one per unit of parental mass. The root's waiting time has mean one.
At site $k\ge2$ the chosen family has mass $2^k$, so its waiting time is exponential
with mean $2^{-k}$, independently of the preceding waiting times. Their sum $S$ has expectation
$1+\sum_{k\ge2}2^{-k}<\infty$. On $\{S<\zeta\}$, the full population would have infinitely
many births on $[0,S]$, although each compact interval before $\zeta$ contains only finitely
many births. Thus $\zeta\le S<\infty$ almost surely.
\end{example}

We return to Example~\ref{ex:no-uniform-tail} and keep the birth rate and
offspring mass at each site fixed. Sending the offspring from $k$ to $k+1$
changes the explosion behavior and yields nonuniqueness for a strictly
positive initial function. We keep $b=c=\eta=0$. The new kernel is
$H(k,\dd\nu)=\delta_{2^k\delta_{k+1}}(\dd\nu)$.

Each family keeps its mass and gives birth at rate equal to that mass.
To apply~\eqref{eq:fixed-function-gap}, we seek a strictly positive $f$
for which $\E_{\delta_k}X_t^{(n)}(f)$ stays bounded as $n$ increases
for each $k\in\N$.
A birth at $k$ places mass $2^k$ at $k+1$. We choose $f$ so that each
retained birth at $k$ adds $f(k)$ to $X^{(n)}(f)$. Thus
$2^kf(k+1)=f(k)$, which with $f(1)=1$ gives $f(k)=2^{-k(k-1)/2}$.
At cutoff $n$ such births are retained precisely when $2^k\le n$.

\begin{proposition}[Strict separation of the extremal solutions]\label{prop:separation}
For the kernel $H$ and function $f$ above, put
$D_k(t)=V_tf(k)-\underline V_tf(k)$. For $k\in\N$ and $t>0$,
\[
 \E_{\delta_k}S_t(f)=e^t f(k),\qquad
 \Pp_{\delta_k}(\zeta\le t,\ S_t(f)<\infty)>0.
\]
For every $t>0$ we have
\[
 0<D_k(t)<t\quad(k\in\N),\qquad
 \lim_{k\to\infty}D_k(t)=\norm{V_tf-\underline V_tf}=t.
\]
More precisely,
\begin{equation}\label{eq:separation-bound}
 0<t-D_k(t)\le 2^{1-k}+(e^t-1)f(k),
\end{equation}
and, uniformly for $t$ in compact subsets of $(0,\infty)$,
\begin{equation}\label{eq:separation-asymptotic}
 t-D_k(t)\sim C2^{-k}\quad(k\to\infty),\qquad
 C=\E_{\delta_1}\zeta\in(1,2).
\end{equation}
\end{proposition}

\begin{proof}
Start from $\delta_k$. At cutoff $n$, the last reachable site is $k+d$,
where $d=\max\{\lfloor\log_2 n\rfloor-k+1,0\}$. Put
$a_j(t)=f(k+j)\E_{\delta_k}X_t^{(n)}(\{k+j\})$ for $0\le j\le d$.
Then $a_0(t)=f(k)$. For $j<d$, each unit of mass at $k+j$ gives birth
at rate one and each birth adds $f(k+j)$ to the weighted mass at $k+j+1$.
Integrating against~\eqref{eq:family-birth-intensity} and summing over
the families at $k+j$ gives $a_{j+1}(t)=\int_0^t a_j(s)\dd s$. Hence
\[
 \E_{\delta_k}X_t^{(n)}(f)=f(k)\sum_{j=0}^d\frac{t^j}{j!}
      \uparrow f(k)e^t.
\]
Monotone convergence gives $\E_{\delta_k}S_t(f)=e^t f(k)$. Since the
weighted mass is nondecreasing in time, finiteness at all positive
integer times gives $S_t(f)<\infty$ for all finite $t$ almost surely.

Follow the first child of each successive family as in
Example~\ref{ex:infinite-mean-no-tail}. The waiting times are independent
exponentials with means $1,2^{-k},2^{-k-1},\ldots$, and their sum bounds
$\zeta$ from above. In particular, $\E_{\delta_1}\zeta\le2$. For any
$t>0$, choose a tail of this sum with mean less than $t/4$. With
probability greater than $1/2$ the tail is less than $t/2$, and the
independent finite initial sum is less than $t/2$ with positive probability.
Thus $\Pp_{\delta_k}(\zeta<t)>0$. Since $S_t(f)<\infty$ almost surely,
\eqref{eq:fixed-function-gap} gives $D_k(t)>0$.

We next relate $D_k(t)$ to the lifetime. By~\eqref{eq:laplace} and
Jensen's inequality, $\underline V_tf(k)\le e^t f(k)$. The initial
family retains its unit mass at $k$, so $X_t(f)\ge f(k)$ on $\{t<\zeta\}$.
The second identity in~\eqref{eq:laplace} gives $V_tf(k)\ge f(k)+e_t(k)$.
Together with~\eqref{eq:extremal-gap} this yields
\begin{equation}\label{eq:separation-error}
 0\le e_t(k)-D_k(t)\le(e^t-1)f(k).
\end{equation}

Each child of the initial family starts a subtree from $2^k\delta_{k+1}$.
Measure time from its birth and disregard the types used for the cutoffs.
In this subtree replace each site $j$ by $j-k$, divide all masses by $2^k$
and multiply all times by $2^k$. A family of original mass $m$ now has
mass and birth rate $m/2^k$, and each birth at $j-k$ places mass $2^{j-k}$
at $j-k+1$. By the independent Poisson construction the rescaled tree
has the law of the tree started from $\delta_1$. The first accumulation
time of births is multiplied by $2^k$. Thus~\eqref{eq:extremal-gap} gives
\[
 \exp\{-2^ke_s(k+1)\}
   =\Pp_{2^k\delta_{k+1}}(\zeta>s)
   =\Pp_{\delta_1}(\zeta>2^ks).
\]
Substituting in~\eqref{eq:mild} with initial function zero gives
\begin{equation}\label{eq:scaled-lifetime}
 t-e_t(k)=\int_0^t e^{-2^ke_s(k+1)}\dd s
          =2^{-k}\E_{\delta_1}[\zeta\wedge(2^kt)].
\end{equation}
Since $\zeta>0$ almost surely and $C=\E_{\delta_1}\zeta\le2$,
\eqref{eq:separation-error}--\eqref{eq:scaled-lifetime} give
\eqref{eq:separation-bound} and the asserted limit and supremum.
For $0<\delta\le t\le T<\infty$,
\[
 \left|2^k(t-D_k(t))-C\right|
 \le\E_{\delta_1}[(\zeta-2^k\delta)^+]+2^k(e^T-1)f(k)
 \longrightarrow0,
\]
since $\zeta$ is integrable under $\Pp_{\delta_1}$ and $2^kf(k)\to0$.
This proves the uniform asymptotic relation in~\eqref{eq:separation-asymptotic}.

Finally, $\zeta$ dominates the first waiting time, so its distribution
has unbounded support. Taking $k=1$ in~\eqref{eq:scaled-lifetime} gives
$e_t(1)<t$ for $t>0$ and $e_t(1)>t-1$ for $t>1$, since
$\E_{\delta_1}[\zeta\wedge(2t)]<C\le2$. Integrating
$\Pp_{\delta_1}(\zeta>t)=e^{-e_t(1)}$ gives
\[
 1=\int_0^\infty e^{-t}\dd t<C<
 1+\int_1^\infty e^{1-t}\dd t=2.
\]
\end{proof}

Pointwise positivity alone therefore does not imply uniqueness.
The branching mechanisms in Example~\ref{ex:no-uniform-tail}
and Proposition~\ref{prop:separation} agree on constants,
$\phi(k,q1)=e^{-2^kq}-1$. In Example~\ref{ex:no-uniform-tail} the explicit
formula gives $V_t0=0$, hence conservativeness by
Theorem~\ref{thm:cumulants}\textup{(iii)}. With the offspring sent to
the next site, the process explodes almost surely from $\delta_1$.

\subsection{An atom in the lifetime distribution under continuous motion}

Without spatial motion, Theorem~\ref{thm:no-motion} gives a continuous density at finite times.
A continuous deterministic motion can carry the entire population successively through
regions with increasing offspring sizes. In the following example these regions
accumulate as the first coordinate approaches one. The lifetime distribution has
an atom at time one even though the birth rates satisfy~\eqref{eq:uniform-tail}
and $\phi(\cdot,f)$ is continuous for every continuous $f\ge0$.

\begin{example}\label{ex:lifetime-atom}
Let $E=[0,1]\times\{0,1\}$, and let the motion be the deterministic
flow
\[
 \xi_t(x,i)=((x+t)\wedge1,i).
\]
This is a conservative Feller process with continuous paths. Put
$t_0:=0$, $t_n:=1-2^{-n}$, $I_n:=(t_{n-1},t_n)$ and $M_n:=2^{4n}$.
Define
\[
 a_n(x):=
 \begin{cases}
 2\min\{x-t_{n-1},t_n-x\},&x\in I_n,\\
 0,&x\notin I_n,
 \end{cases}
\]
and take $b=c=\eta=0$ and
\begin{equation}\label{eq:atom-kernel}
 H((x,i),\dd\nu)=\sum_{n\ge1}a_n(x)
               \delta_{M_n\delta_{(x,1-i)}}(\dd\nu).
\end{equation}
Then
\begin{equation}\label{eq:atom-lifetime}
 \Pp_{\delta_{(0,0)}}(\zeta\in\{1,\infty\})=1,
 \qquad
 \Pp_{\delta_{(0,0)}}(\zeta=1)>0,
 \qquad
 \Pp_{\delta_{(0,0)}}(\zeta=\infty)>0.
\end{equation}
\end{example}

\begin{proof}
The intervals $I_n$ have disjoint interiors. The height and area of
the $n$th triangular function are
\[
 \|a_n\|=2^{-n},\qquad
 \lambda_n:=\int_{I_n}a_n(x)\dd x=2^{-2n-1},\qquad
 \sum_{n\ge1}\lambda_n=\frac16.
\]
All offspring masses exceed one, so $A=0$, $L=1/2$ and
$\rho_k=\sup_{n:M_n>k}2^{-n}\to0$. At the midpoint $x_n$ of $I_n$, however,
\[
 \int_{\{\nu(1)>1\}}\nu(1)H((x_n,i),\dd\nu)
   =a_n(x_n)M_n=2^{3n}.
\]
Thus~\eqref{eq:uniform-tail} holds although the first moments of the large
offspring measures are unbounded in space.

The countable sum in~\eqref{eq:atom-kernel} defines a Borel kernel.
For continuous $f\ge0$ and $x\in I_n$,
\[
 \phi((x,i),f)
       =a_n(x)(e^{-M_nf(x,1-i)}-1).
\]
This expression is continuous inside each interval and vanishes at
its endpoints. As $x\uparrow1$, its absolute value is bounded by
the corresponding height $2^{-n}$, which tends to zero. Thus $\phi(\cdot,f)$ and $\phi_k(\cdot,f)$ are continuous on $E$ for every nonnegative continuous $f$ and every cutoff $k$.

Work under $\Pp:=\Pp_{\delta_{(0,0)}}$. At time $t<\zeta\wedge1$
all mass has first coordinate $t$. Indeed, since $\phi_1=0$, each family
follows the deterministic flow with constant mass, and each child starts
at the first coordinate of its parent. A birth
in $I_n$ adds $M_n$ units at the opposite second coordinate. Thus the total mass $X_t(1)$
is nondecreasing before $\zeta\wedge1$, and in $I_n$ the birth rate at time $t$ from total
mass $z$ is $a_n(t)z$.

Fix $N\ge1$. By~\eqref{eq:atom-kernel}, every birth before $t_N\wedge\zeta$ has offspring
mass at most $M_N$. On $\{\zeta\le t_N\}$ this contradicts Lemma~\ref{lem:first-omitted-birth},
which requires a birth of mass greater than $M_N$ strictly before a finite explosion.
Hence $\Pp(\zeta\le t_N)=0$ for each $N$, and $t_N\uparrow1$ gives $\zeta\ge1$ almost surely.

On $\{\zeta>1\}$ only finitely many families have been born by time one. They are all at first
coordinate one, where they remain and the birth rate is zero. Hence $\zeta=\infty$ on this event.
Before the first birth the root has unit mass, so
\[
 \Pp(\zeta=\infty)\ge\Pp(\text{no birth before time }1)
       =\exp\{-\textstyle\sum_n \lambda_n\}=e^{-1/6}.
\]

To obtain positive probability of explosion, let $A_n$ be the event of at least one birth in
$I_n$. Until the first such birth, the families present at $t_{n-1}$ have constant masses and
their independent Poisson marks have combined rate $a_n(t)X_{t_{n-1}}(1)$.
Conditioning on the family history at $t_{n-1}$ therefore gives
\[
 \Pp(A_n^c\mid\mathcal H_{t_{n-1}})=\exp\{-\lambda_n X_{t_{n-1}}(1)\}.
\]
In particular $\Pp(A_1)=1-e^{-1/8}$. On $\bigcap_{j<n}A_j$ with $n\ge2$ we have
$X_{t_{n-1}}(1)\ge M_{n-1}$, so the conditional probability of no birth in $I_n$ is at most
$\exp\{-\lambda_n M_{n-1}\}=\exp\{-2^{2n-5}\}$.
Since $\bigcap_{j<n}A_j\in\mathcal H_{t_{n-1}}$, successive
conditioning and continuity from above give
\begin{equation}\label{eq:atom-product}
 \Pp\left(\bigcap_{n\ge1}A_n\right)
 \ge(1-e^{-1/8})\prod_{n=2}^{\infty}
                    (1-e^{-2^{2n-5}})>0.
\end{equation}
Indeed, $\sum_{n\ge2}e^{-2^{2n-5}}<\infty$ and each factor is positive. On $\bigcap_n A_n$
infinitely many births occur before time one. Since $\zeta\ge1$ almost surely, this gives $\zeta=1$
and proves~\eqref{eq:atom-lifetime}.
\end{proof}

The motion in this example is Hunt, so the absorbed process is Hunt on $M_\Delta(E)$.
On $\{\zeta=1\}$ the total mass $X_t(1)$ tends to infinity
almost surely as $t\uparrow1$ by Theorem~\ref{thm:realization}\textup{(ii)}.
Since $E$ is compact, $1\in C_c(E)$, so $X_t$ cannot converge vaguely
to a Radon measure on $E$. In the topology of $M_\Delta(E)$, we have
$X_t\to\Delta=X_1$ almost surely on this event.

\bigskip
\noindent\textbf{Acknowledgments.} The authors thank Professor Zenghu Li for very helpful discussions and suggestions.
The authors also used generative AI tools to assist with the literature review and the preparation and revision of the manuscript.

\end{document}